\documentclass[a4paper, 11pt]{article}

\pdfoutput=1
\usepackage[utf8]{inputenc}
\usepackage[english]{babel}
\usepackage{enumerate}
\usepackage{amsfonts,amsmath,amssymb,amsthm,bbm,bm}
\usepackage{mathrsfs}
\usepackage{mathtools}
\usepackage{fullpage}
\usepackage{xcolor}
\usepackage{soul}
\usepackage{forest}
\usepackage{booktabs}
\setstcolor{red}

\usepackage{graphicx}
\usepackage{caption}
\usepackage{subcaption}

\usepackage{tikz}
\usepackage{pgfplots}

\usepackage{algorithm, algpseudocode}

\usepackage[style=alphabetic,backend=biber, sorting = nyt, maxbibnames=99]{biblatex}
\usepackage{sepfootnotes}
\usepackage[hyperfootnotes=false]{hyperref}
\hypersetup{colorlinks}
\usepackage[colorinlistoftodos]{todonotes}

\usepackage{thmtools}
\usepackage{hyperref}
\usepackage[capitalise]{cleveref}

\hypersetup{
    colorlinks=true,
    citecolor=blue,    
    linkcolor=blue,    
    urlcolor=blue     
}

\newtheorem{theorem}{Theorem}[section]
\newtheorem{corollary}[theorem]{Corollary}

\newtheorem{lemma}[theorem]{Lemma}
\newtheorem{proposition}[theorem]{Proposition}

\theoremstyle{remark}
\newtheorem{remark}[theorem]{Remark}

\theoremstyle{definition}
\newtheorem{definition}[theorem]{Definition}
\newtheorem{example}[theorem]{Example}
\newtheorem{problem}[theorem]{Problem}

\newcommand{\E}{\mathbb{E}}
\newcommand{\R}{\mathbb{R}}
\newcommand{\N}{\mathbb{N}}

\newcommand{\T}{\mathbb{T}}

\newcommand{\image}{\operatorname{Im}}

\newcommand{\cL}{\mathscr{L}}

\def\cA{{\mathcal{A}}}

\def\cC{{\mathcal{C}}}

\def\cF{{\mathcal{F}}}

\def\cI{{\mathcal{I}}}

\def\cL{{\mathcal{L}}}

\def\cN{{\mathcal{N}}}

\def\cP{{\mathcal{P}}}

\def\cR{{\mathcal{R}}}

\def\cT{{\mathcal{T}}}
\def\cU{{\mathcal{U}}}

\newcommand{\W}{\mathcal{W}}
\newcommand{\AW}{\mathcal{AW}}

\newcommand{\Tr}{\mathrm{Tr}}

\numberwithin{equation}{section}

\title{Distributionally robust Kalman filter under\\ adapted Wasserstein ambiguity}

\author{Beatrice Acciaio\thanks{Department of Mathematics, ETH Z\"{u}rich, Switzerland. \emph{beatrice.acciaio@math.ethz.ch}}, Songyan Hou\thanks{Department of Mathematics, ETH Z\"{u}rich, Switzerland.  \emph{songyan.hou@yahoo.com}}, Elias Kolleck\thanks{Department of Mathematics, ETH Z\"{u}rich, Switzerland. \emph{elias.kolleck@math.ethz.ch}}}

\begin{document}

\maketitle

\begin{abstract}
We develop a distributionally robust Kalman filter with uncertainty in the joint law of the state and measurement noises over the full horizon. The ambiguity set is an adapted Wasserstein-$2$ ball around a nondegenerate Gaussian nominal law, restricted to laws that satisfy an affine conditional moment structure and preserve the nominal mean and conditional-mean coefficients. These laws may be non-Gaussian and differ in their conditional covariances. We derive a tractable decomposition of the adapted Bures-Wasserstein distance in terms of conditional covariances. Using an adapted Gelbrich bound, we show that moment-matched Gaussian counterparts remain admissible. We establish strong minimax duality and prove the existence of a saddle point with an affine estimator and a Gaussian least-favorable law. We characterize the unique robust estimator through the unique least-favorable covariance, and derive an equivalent semidefinite program (SDP). Finally, we implement the SDP with $O(\tau^{3.5}\log(\tau))$ computational complexity in the horizon $\tau$, under suitable conditions.
\end{abstract}


\section{Introduction}
The Kalman filter, as introduced by Rudolf Kalman \cite{Kalman1960}, is a classical method for estimating the hidden state of a linear dynamical system from noisy measurements. Under some standard assumptions, the Kalman filter minimizes the mean squared estimation error by computing the conditional expectation of the state given the observations available up to the current time. However, its performance can deteriorate significantly when the assumed noise distribution is misspecified \cite[p. 284-290]{GrewalAndrews2001}. Distributionally robust filtering addresses this issue by considering an ambiguity set of plausible noise distributions around a nominal model and minimizing the worst-case estimation error over this set.

A central question is the choice of an ambiguity set that captures the relevant deviations from the nominal model law, and against which the estimator is robust. Ideally, this set should be large enough to contain a wide array of plausible deviations from the nominal law without including implausible distributions that make the estimator overly conservative. A common choice is to consider a (possibly restricted) Wasserstein ball around the nominal law, as done in \cite{121,NguyenShafieezadehAbadehKuhnEsfahani2021,123,122a,122b}. In dynamical systems, however, the degree of uncertainty may vary over time, and its allocation across time steps may be unknown. This motivates imposing a single ambiguity budget on the joint law of the entire noise process, rather than at individual time steps.

For such full-horizon ambiguity in law of stochastic processes, the choice of distance is particularly important, as it should account for their temporal information structure. The classical Wasserstein distance fails to capture this structure \cite{AW4}. Therefore constructing a ball using it may include process laws whose temporal structure differs unreasonably from the nominal model, thus leading to overly conservative estimators. Recent refinements, notably the adapted Wasserstein distance, address precisely this limitation by explicitly incorporating the temporal information structure of the processes and controlling discrepancies between their conditional distributions \cite{AW2,AW4,BlanchetLarssonParkWiesel2024}, making them particularly well suited for constructing ambiguity sets around process laws.

In this paper, we develop a distributionally robust Kalman filter with ambiguity in the full-horizon joint law of the state and measurement noise, quantified by the adapted Wasserstein-$2$ distance. However, even with a distance that respects the temporal information structure, additional restrictions may be needed to ensure that the ambiguity set captures plausible deviations from the nominal model while remaining tractable. To this end, we introduce the affine conditional moment structure (ACMS) for process laws, which requires the conditional means to depend affinely on the past, and the conditional covariances to be independent of the process history. This condition is satisfied by all Gaussian processes whilst it also allows for non-Gaussian laws and temporal interdependence. Our specific choice of ambiguity set is an adapted Wasserstein-$2$ ball around a Gaussian nominal noise law, restricted to laws satisfying (ACMS) and sharing the nominal mean and conditional-mean structure. In other words, the conditional-mean dynamics are preserved, while the conditional covariances are allowed to vary.

A key tool in our analysis of this ambiguity set is the adapted Bures-Wasserstein distance, which arises naturally when considering the adapted Wasserstein distance on Gaussians \cite{AW0,AW1}. We derive a tractable decomposition of the latter in the conditional covariances associated with (ACMS) laws. To extend this covariance-based perspective beyond Gaussian laws, we show that (ACMS) implies the martingale difference condition required for the adapted Gelbrich bound of \cite{GunasingamWong2026}. For a Gaussian nominal law, this bound shows that every admissible noise law has an admissible Gaussian counterpart with the same mean and covariance. Consequently, the admissible covariance structures can be characterized through Gaussian laws, even though the ambiguity set also contains non-Gaussian alternatives.

For nondegenerate Gaussian nominal laws, we show strong minimax duality and prove existence of a saddle point consisting of an affine estimator and a Gaussian least-favorable law. In other words, although our formulation allows for arbitrary causal estimators and non-Gaussian laws, it is sufficient to consider affine estimators and Gaussians. We further establish uniqueness of the robust estimator and least-favorable covariance, and characterize the former as the conditional expectation under the Gaussian law corresponding to the latter covariance. To make the resulting optimization problem computationally tractable, we derive an equivalent semidefinite program (SDP). By exploiting the special covariance structure induced by our ambiguity set, we develop an efficient implementation with a computational complexity of $O(\tau^{3.5}\log(\tau))$ in the time horizon $\tau$, under suitable conditions. Finally, two numerical examples illustrate our findings. The first considers two Gaussian noise laws with identical conditional-mean structures but strongly different temporal information structure. It demonstrates how classical Wasserstein ambiguity can lead to overly conservative filters by admitting alternative laws that substantially alter the nominal information structure, whereas adapted Wasserstein ambiguity accounts for and penalizes these differences. The second example investigates estimation performance and computational runtime in a position-velocity tracking problem.

The paper is structured as follows. Section 2 reviews the relevant concepts in adapted optimal transport, including the adapted Wasserstein-$2$ and adapted Bures-Wasserstein distances. Section 3 introduces path laws satisfying (ACMS), studies their covariance structure and derives a tractable decomposition of the adapted Bures-Wasserstein distance in terms of conditional covariances. Building on the results from Sections 2 and 3, Section 4 formulates and then studies the robust filtering problem, establishes minimax duality and the saddle-point and uniqueness results, derives an equivalent SDP, and presents an efficient implementation. Finally, we present two numerical examples. The appendix contains some auxiliary results and postponed proofs.

\subsection*{Related works}
Among existing approaches to distributionally robust Kalman filtering, our closest point of comparison is \cite{122a}, which studies distributionally robust Kalman filtering under full-horizon Wasserstein-$2$ ambiguity in the joint noise law. They derive a finite-horizon SDP with computational complexity $O(\tau^6)$ for fixed system dimensions and accuracy. In contrast, we use the adapted Wasserstein-$2$ distance, restricting ambiguity to laws with a fixed mean and affine conditional-mean structure. Notably, our choice of ambiguity set induces a special covariance structure which we exploit to implement our SDP with complexity $O(\tau^{3.5}\log(\tau))$ under suitable conditions. Several of our proofs were inspired by or extend ideas from \cite{122a}.

Other works differ in their choice of ambiguity set, both in scope and structure. \cite{Han2025} develops a recursive distributionally robust Kalman filter restricted to centered Gaussian noise laws, quantifying proximity via an optimal transport formulation obeying a modified bicausality condition over two consecutive time steps. In contrast, our formulation considers adapted Wasserstein ambiguity over the full horizon and allows non-Gaussian alternatives. \cite{123} considers full-horizon Wasserstein-$2$-based ambiguity in the measurement noise only, restricting to noises satisfying a martingale-difference constraint, whereas our ambiguity set concerns the joint law of the state and measurement noises.

In contrast to approaches taking into account the full horizon, \cite{121,122b} instead impose Wasserstein-$2$ ambiguity stagewise. \cite{121} considers ambiguity in the joint state-measurement distribution, rather than on the noises, and restricts to considering only Gaussian laws. \cite{122b} imposes separate ambiguity sets for the state and measurement noises, while assuming independence across time and between the noises. Beyond the dynamic setting, \cite{NguyenShafieezadehAbadehKuhnEsfahani2021} studies static, distributionally robust mean-square estimation under separate Wasserstein-$2$ ambiguity sets for the state and measurement laws.

The present paper crucially builds on recent developments in optimal transport. \cite{AW0} derives explicit formulae for the adapted Wasserstein-$2$ distance between Gaussian processes, while \cite{AW1} studies the geometry of the adapted Bures-Wasserstein space of Gaussian processes. Furthermore, \cite{GunasingamWong2026} derives an analogue of the Gelbrich bound \cite{Gelbrich1990} in the adapted case, provided a martingale difference condition holds. Complementing these developments, we derive a tractable decomposition of the adapted Bures-Wasserstein distance for the covariance structure associated with (ACMS) laws and show that (ACMS) implies the martingale difference condition required in \cite{GunasingamWong2026} for the adapted Gelbrich bound.

\subsection*{Notation}
Given a time horizon $T \in \N_0$, we write $\T := \{0,1,\ldots,T\}$ and $\tau := T+1$. We identify the path space $(\R^d)^{\mathbb{T}}$ with $\R^{d \tau}$.
For $\mathcal I,\mathcal J\subseteq\mathbb T$, we view $A_{\mathcal I,\mathcal J} := A \in\R^{p|\mathcal I|\times q|\mathcal J|}$ as the block-matrix $(A_{s,t})_{s\in\mathcal I, t\in\mathcal J}$ with $A_{s,t}\in\R^{p\times q}$. Given integers $r\le s$, we often abbreviate $\{r,\ldots,s\}$ by $r:s$. An example of both in use is $A_{0:t,0:s}=(A_{i,j})_{i \in \{0,\ldots,t\}, j \in \{0,\ldots,s\}} \in \R^{p(t+1)\times q(s+1)}$ for $s,t\in\T$. Furthermore, $0_{n \times m} \in \R^{n \times m}$ denotes the zero matrix, and $I_n \in \R^{n \times n}$ the identity. If the dimensions are clear from the context, we simply write $0$ and $I$, respectively.

We call $A \in \mathbb R^{p N \times q N}$ \textit{block-lower triangular} if $A_{s,t}=0$ for all $t>s$. If $A_{s,t}=0$ for $t \neq s$, we call $A$ \textit{block-diagonal}. Given $S_0 ,\ldots,S_t \in \R^{d \times d}$, we write $\mathrm{diag}(S_0,\ldots,S_t)$ for the block-diagonal matrix $A$ with $A_{j,j}=S_j$ for $j \in \{0,\ldots,t\}$.

We denote by $\mathcal P(\R^N)$ the set of (Borel) probability measures on $\R^N$, and by $\mathcal P_p(\R^N)$ those with finite moment of order $p \in [1,\infty)$. For $\mu \in \mathcal P_1(\R^N)$, we write $m^\mu := \int_{\R^N} x \,\mu(dx) \in \R^N$ for the mean of $\mu$, and if $\mu \in \mathcal P_2(\R^N)$, $\Sigma^\mu := \int_{\R^N} (x-m^\mu)(x-m^\mu)^\top \,\mu(dx) \in \R^{N\times N}$ for its covariance matrix. If $\Sigma \succeq 0$ determines the covariance of some random variables $A$ and $B$, we write $\Sigma_{A,B}:=\operatorname{Cov}[A,B]$. In addition, we define $\cN(\R^{N})$ as the class of Gaussian laws in $\cP(\R^{N})$. 

We write $\mathbb{S}^N$ for the symmetric $\R^{N \times N}$-matrices, $\mathbb{S}_+^N$ for the positive semidefinite, and $\mathbb{S}_{++}^N$ for the positive definite ones. Equivalently to $A\in\mathbb{S}^N_+$ and $A\in\mathbb{S}^N_{++}$, we write $A\succeq 0$ and $A\succ 0$. Moreover, $A \succ B$ and $A \succeq B$ denote the Loewner order, meaning $A - B\succ0$ and $A - B\succeq0$, respectively. The Frobenius norm of $A \in \R^{N \times M}$ is defined by $\|A\|_F := \sqrt{\sum_{i=1}^N \sum_{j=1}^M A_{i,j}^2}$.

Semicolons denote vertical concatenation, while commas denote horizontal concatenation. Hence, for $x \in \R^{d \tau}$, we write $x = (x_t)_{t \in \mathbb{T}} = (x_0;\ldots;x_T) = (x_0^\top,\ldots,x_T^\top)^\top$, with $x_t \in \mathbb R^d$.

\section{Preliminaries on adapted optimal transport}
This section introduces the notions of adapted optimal transport that this paper builds on. We first discuss why the classical Wasserstein distance fails to account for the temporal information structure of stochastic processes, motivating its adapted modification. For Gaussian laws, we explain how the classical and adapted Wasserstein distances give rise to the Bures-Wasserstein and adapted Bures-Wasserstein distance, respectively. Finally, we recall the definition of the chronological inverse.

\subsection{Classical Wasserstein-$2$ distance}
In order to quantify how far two distributions are, a widespread tool are the classical Wasserstein-$p$ distances. Here, we recall the definition of the case $p=2$, used in the present paper. To formalize this, we introduce the notion of a \emph{coupling}, a joint law with the two distributions as marginals.
\begin{definition}[Wasserstein-$2$ distance]
The \emph{Wasserstein-$2$ distance} $\W_2$ on $P_2( \R^{d \tau})$ is defined by
\[
\W^2_2(\mu,\nu):= \inf_{\pi\in\Pi(\mu,\nu)} \int_{\R^{d \tau} \times \R^{d \tau}} {\|x-y\|}^2_2\,\pi(d x,d y), \quad \mu,\nu \in \mathcal P_2( \R^{d \tau}),
\]
where $\Pi(\mu,\nu) := \left\{ \pi \in \cP\bigl(\R^{d \tau} \times \R^{d \tau}\bigr) \mid \pi(\,\cdot \times \R^{d \tau}) = \mu(\cdot),\; \pi(\R^{d \tau} \times \cdot) = \nu(\cdot) \right\}$ is the set of couplings of $\mu$ and $\nu$.
\end{definition}
While $\W_2$ remains hard to compute for general laws $\mu$ and $\nu$, when these are both Gaussian, it allows for an explicit expression; see \cite{Gelbrich1990}.
\begin{proposition}[Wasserstein-$2$ distance on Gaussians]\label{W2onGaussian}
Let $\mu, \nu \in \cN(\R^{d \tau})$. Then
\[
\W^2_2(\mu,\nu)
=
\|m^\mu-m^\nu\|_2^2
+
\Tr\left(\Sigma^\mu+\Sigma^\nu - 2\bigl({(\Sigma^\nu)}^{1/2}{\Sigma^\mu} {(\Sigma^\nu)}^{1/2}\bigr)^{1/2} \right).
\]
\end{proposition}
Motivated by the above formula, the Bures-Wasserstein distance between positive semidefinite matrices is defined as the Wasserstein-$2$ distance between centered Gaussian laws with the corresponding covariance matrices.
\begin{definition}[Bures-Wasserstein distance]\label{BuresWasserstein}
The \emph{Bures-Wasserstein distance} $d_{\mathrm{BW}}$ on $\mathbb{S}^{d\tau}_{+}$ is defined by
\[
d^2_{\mathrm{BW}}(\Sigma^\mu,\Sigma^\nu)
:=
\Tr\left(\Sigma^\mu+\Sigma^\nu - 2\bigl({(\Sigma^\nu)}^{1/2}{\Sigma^\mu} {(\Sigma^\nu)}^{1/2}\bigr)^{1/2} \right), \quad \Sigma^\mu,\Sigma^\nu \in \mathbb{S}^{d\tau}_{+}.
\]
\end{definition}
One remarkable result, which we will later extend to the adapted case, is that one may bound the $\W_2$ distance between two laws by the same distance between their Gaussian counterparts, as proven in \cite{Gelbrich1990}.
\begin{proposition}[Gelbrich bound]\label{gelbrich-bound}
Let $\mu, \nu \in \cP_2(\R^{d \tau})$. Then
\[
\|m^\mu-m^\nu\|_2^2+d_{\mathrm{BW}}^2(\Sigma^\mu,\Sigma^\nu)
\,
\leq \, \W^2_2(\mu, \nu).
\]
Moreover, equality holds when both $\mu$ and $\nu$ are Gaussian.
\end{proposition}
Quantifying the difference between two process laws via the classical Wasserstein distance is appropriate when the temporal structure is irrelevant, but it is inadequate when it matters how information is revealed over time. This is illustrated by this classical example, see \cite{AW4}.

\begin{example}
Fix $\varepsilon >0$ and consider the two path laws $\mu = \frac12\,\delta_{(0,0,1)}+\frac12\,\delta_{(0,0,-1)}$ and $\nu=\frac12\,\delta_{(0,\varepsilon,1)}+\frac12\,\delta_{(0,-\varepsilon,-1)}$. After observing the first two values, no information about the third value has been revealed for the former process, while it is completely determined for the latter process. Hence, the information structures of $\mu$ and $\nu$ is substantially different. Regardless, $\W_2(\mu,\nu) \le \varepsilon$ since the transport map $T:\R^3\to\R^3, \; T(\omega_0,\omega_1,\omega_2)=\bigl(0,\varepsilon\,\mathrm{sgn}(\omega_2),\,\omega_2\bigr)$ induces the coupling $\pi := (\mathrm{id}_{\R^3},T)_\# \mu \in \Pi(\mu,\nu)$. However, $T$ uses information from time $2$ to determine its time-$1$ component. Thus, for the coordinate process $X$ with law $\mu$, the process $T(X)$ is not adapted to the natural filtration of $X$. This illustrates how the formulation of $\W_2$ may disregard the information structure of process laws.
\end{example}

\subsection{The adapted Wasserstein-$2$ distance}
To overcome the above shortcoming of the classical Wasserstein distance, we review its adapted modification. For $\pi \in \Pi(\mu,\nu)$, let $\pi_x$ and $\pi_y$ denote a regular conditional distribution of the second coordinate given the first coordinate and vice versa, so that
\[
   \pi(dx,dy)=\pi_x(dy)\mu(dx)=\pi_y(dx)\nu(dy). 
\]
\begin{definition}[Bicausal couplings]\label{causality}
Let $\mu, \nu \in \cP(\R^{d \tau})$. A coupling $\pi \in \Pi(\mu, \nu)$ is called \emph{bicausal between $\mu$ and $\nu$} if for all $t \in\T$ and $B \in \cF_t$, the maps $\R^{d \tau} \ni x \mapsto \pi_x(B)$ and $\R^{d \tau} \ni y \mapsto \pi_y(B)$ are both $\cF_t$-measurable. The set of all such couplings is denoted by $\Pi_{bc}(\mu, \nu)$.
\end{definition}
\begin{remark}[Interpretation of bicausality]
For $\mu, \nu \in \cP(\R^{d \tau})$, $\pi \in \Pi(\mu, \nu)$, consider the coordinate processes $X_t(x,y)=x_t$ and $Y_t(x,y)=y_t$ on the probability space $(\R^{d \tau} \times \R^{d \tau}, \pi)$. Bicausality of $\pi$ means that, for every $t \in \T \setminus \{T\}$, the conditional independence relations
\[
Y_{0:t} \perp X_{t+1:T} \mid X_{0:t},
\qquad
X_{0:t} \perp Y_{t+1:T} \mid Y_{0:t},
\]
hold \cite{AW2}. In other words, observing both processes up to time $t$ reveals no more about the future of one process than observing the history of this one process alone. Bicausality should hence be understood as nonanticipativity, as opposed to statistical causality. The independent coupling $\mu \otimes \nu$ is bicausal, for example.
\end{remark}

Restricting to bicausal couplings, we obtain the following modification of the Wasserstein-$2$ distance.
\begin{definition}[Adapted Wasserstein-$2$ distance]
The \emph{adapted Wasserstein-$2$ distance} $\AW_2$ on $\cP_2(\R^{d \tau})$ is defined by
\begin{equation}
\label{AdaptedW2}
\AW^2_2(\mu,\nu) := \inf_{\pi \in \Pi_{bc}(\mu,\nu)}
\int_{\R^{d \tau} \times \R^{d \tau}} \|x-y\|_2^2\,\pi(dx,dy), \quad \mu,\nu \in \mathcal P_2( \R^{d \tau}).
\end{equation}
\end{definition}

\begin{remark}[Comparison of $\AW_2$ to $\W_2$]
Since for all $\mu,\nu\in\cP_2(\R^{d\tau})$, $\Pi_{\mathrm{bc}}(\mu,\nu) \subseteq \Pi(\mu,\nu)$, then clearly
\[
\W_2(\mu,\nu) \leq \AW_2(\mu,\nu).
\]
Conversely, under suitable regularity assumptions on the considered measures, upper bounds on $\mathcal{AW}_2$ in terms of the classical Wasserstein distance have been established; see \cite{BlanchetLarssonParkWiesel2024} for estimates under the assumption of Lipschitz kernels, and \cite{AcciaioHouPammer2025} for estimates under Sobolev regularity of the densities.
\end{remark}

\subsection{Adapted Wasserstein-$2$ distance on Gaussian path laws}
To express the adapted Wasserstein-$2$ distance between Gaussian laws in terms of their covariance matrices in the same spirit of Definition \ref{BuresWasserstein}, we will make use of Cholesky factors. Every $\Sigma \in \mathbb{S}_+^{d \tau}$ admits a Cholesky decomposition $\Sigma=L L^\top$ with $L \in \R^{d \tau \times d \tau}$ lower-triangular, which need not be uniquely determined when $\Sigma$ is singular. Uniqueness is restored by considering the so-called \emph{minimal Cholesky factor}. We adapt the following result from \cite[p. 18]{GunasingamWong2026}.
\begin{lemma}[Minimal Cholesky factor]\label{MinimalCholeskyFactor}
Every $\Sigma \in \mathbb{S}^{d \tau}_+$ admits a unique lower-triangular matrix $L \in \R^{{d \tau} \times {d \tau}}$ with nonnegative diagonal such that $L L^\top = \Sigma$ and, for every scalar index $i \in \{1,\ldots,d\tau\}$, the $i$-th column of $L$ vanishes whenever $(L)_{ii}=0$. $L$ is called the \emph{minimal Cholesky factor} of $\Sigma$ and denoted by $\cC_{\min}(\Sigma)$.
\end{lemma}

\begin{remark}[Usefulness of the minimal Cholesky factor]
When the covariance matrix is singular, the Cholesky factorization need not be unique. Some factorizations may artificially reveal information about future values which is not available from the process law itself. Using the minimal Cholesky factor is hence useful in the explicit formula for $\AW_2$ on Gaussians, as it only depends on the Gaussian law then, not on an arbitrary singular factorization with extra information.
\end{remark}

The distance $\AW_2$ on Gaussian laws admits an explicit expression in terms of their means and the minimal Cholesky factors of their covariance matrices, as proven in \cite[p. 15]{AW1}.

\begin{proposition}[$\AW_2$ on Gaussian path laws]\label{ClosedFormAW2Gaussian}
Let $\mu,\nu \in \cN(\R^{d \tau})$ with $L=\cC_{\min}(\Sigma^\mu)$, $M=\cC_{\min}(\Sigma^\nu)$, and for each $t \in \T$, let $\bigl(\sigma_i((L^{\top} M)_{t,t})\bigr)_{i \in \{1, \ldots, d\}}$ be the singular values of the matrix-block $(L^{\top} M)_{t,t}$. Then
\begin{align*}
\AW^2_2(\mu,\nu) = \|m^\mu-m^\nu\|_2^2 + \|L\|_{\mathrm{F}}^2 + \|M\|_{\mathrm{F}}^2 - 2 \sum_{t = 0}^{T} \sum_{i = 1}^d \sigma_i((L^{\top} M)_{t,t}).
\end{align*}
\end{proposition}

As in the classical setting, omitting the mean term in Proposition~\ref{ClosedFormAW2Gaussian} yields the adapted Bures-Wasserstein distance between the minimal Cholesky factors of covariances. To simplify the tractable decomposition developed in Section~\ref{sect:ACMS}, we also introduce a representation directly in terms of the full covariance matrices, rather than solely their Cholesky factors.
\begin{definition}[Adapted Bures-Wasserstein distance]\label{AdaptedBuresWassersteinD}\label{def:DABW}
Given minimal Cholesky factors $L, M \in \R^{d \tau \times d \tau}$, we define the \emph{adapted Bures-Wasserstein distance}\footnote{Strictly speaking, $d_{ABW}$ is only a pseudodistance on block-lower triangular matrices. However, it becomes a genuine distance when identifying matrices that differ by right multiplication with a block-diagonal orthogonal matrix; see \cite{AW1}.} $d_{ABW}$ through
\[
d^2_{ABW}(L,M)
:=
\|L\|_{\mathrm{F}}^2 + \|M\|_{\mathrm{F}}^2 - 2 \sum_{t = 0}^{T} \sum_{i = 1}^d \sigma_i((L^{\top} M)_{t,t}).
\]
Further, for $\Sigma^\mu, \Sigma^\nu \in \mathbb{S}_+^{d \tau}$, we write
\[
D_{\mathrm{ABW}}(\Sigma^\mu,\Sigma^\nu):=d_{\mathrm{ABW}}(\cC_{\min}(\Sigma^\mu),\cC_{\min}(\Sigma^\nu)).
\]
\end{definition}

Since the minimal Cholesky factor may be singular, its ordinary inverse need not exist. We therefore introduce the chronological inverse, which inverts the submatrix corresponding to its strictly positive diagonal entries. For $\Sigma \in \mathbb{S}_+^{d \tau}$ and $L=\cC_{\min}(\Sigma)$, define $\cI:=\cI_L:=\{i \in [{d \tau}] : (L)_{ii} > 0 \}$. Denote by $E:=E(\cI_L) \in \R^{{d \tau} \times |\cI_L|}$ the matrix whose columns are the $\R^{d \tau}$-Cartesian unit vectors corresponding to the indices $\cI_L$, in increasing order. For example, if $\cI_L=\{1,3,5\}$, then $E(\cI_L)=(e_1,e_3,e_5)$, where $e_j$ is the $\R^{d \tau}$-Cartesian unit vector to index $j$. We further denote $P_\cI:=E E^\top = \mathrm{diag}(\mathbf{1}_\cI(1), \ldots, \mathbf{1}_\cI(d \tau))$, where $\mathbf{1}_\cI$ denotes the indicator of $\cI$. Since $L_{\cI,\cI} = E^\top L E$ is then lower-triangular with non-vanishing diagonal, it is invertible. We define the following, analogous to \cite[p. 19]{GunasingamWong2026}.
\begin{definition}[Chronological inverse]\label{ChronologicalInverse}
Let $\Sigma \in \mathbb{S}_+^{d \tau}$. Then, the chronological inverse of $L=\cC_{\min}(\Sigma)$ is defined by
\[
L^\ominus := E (L_{\cI,\cI})^{-1} E^\top,
\]
with $\cI=\cI_L$ as defined above.
\end{definition}
Intuitively, the above notion inverts on the (sub-)blocks given through the indices in $\cI$, and sets the remaining row- and column-entries equal to $0$.

\section{Path laws satisfying (ACMS)}\label{sect:ACMS}
Gaussian processes have the nice property that their conditional means are affine in the past, while their conditional covariances do not depend on their history. In this section, we retain these properties without requiring Gaussianity. This allows us to consider non-Gaussian noise laws in our robust filtering problem, while preserving sufficient structure to obtain a tractable formulation. We investigate the mean and covariance of such laws and relate them to the martingale difference condition introduced in \cite{GunasingamWong2026}. The latter allows us to apply their adapted Gelbrich lower bound. We then derive a tractable decomposition of the adapted Bures-Wasserstein distance, which, together with this bound, allows a finite-dimensional reformulation of the filtering problem.

\subsection{Definition and basic properties}
Given $\mu \in \mathcal{P}(\R^{d \tau})$, let $X=(X_t)_{t \in \T} \sim \mu$. For $t < T$, denote by $\mu_{0:t}=\cL(X_{0:t})$ the history marginal and by $\mu_{x_{0:t}}=\cL(X_{t+1} | X_{0:t}=x_{0:t})$ a regular conditional law of $X_{t+1}$ given the history $x_{0:t}$.

\begin{definition}[Affine conditional moment structure]\label{ACMSdefinition}
Let $\mu \in \cP_2(\R^{d\tau})$. We say that $\mu$ \textit{satisfies (ACMS)} if for all $t \in \T \setminus\{T\}$ there exist $A^{\text{Cov}}_{t+1} \in \mathbb{S}^{d}_+$, $a_{t+1} \in \R^d$ and $A^{\text{M}}_{t+1} \in \R^{d \times d(t+1)}$ such that, for $\mu$-almost every $x_{0:t}$,
\[
\left\{
\begin{aligned}
m^{\mu_{x_{0:t}}} 
&=
A^{\text{M}}_{t+1} x_{0:t} + a_{t+1}, \\[0.4em]
\Sigma^{\mu_{x_{0:t}}}
&=
A^{\text{Cov}}_{t+1}.
\end{aligned}
\right.
\]
Moreover, we set $A^{\text{Cov}}_{0} := \Sigma^{\mu}_{0,0}$, $a_0 := m_0^\mu$, and $A_0^M := 0$. We refer to $(a_t)_{t \in \T}$, $(A^{\text{Cov}}_t)_{t \in \T}$, and $(A^{\text{M}}_t)_{t \in \T}$ as the \textit{structural families} of $\mu$.
\end{definition}

\begin{remark}[Shorthand vector notation for structural families]\label{ShorthandVectorNotation}
In what follows, we identify $(A_t^{\mathrm{Cov}})_{t\in\T}$ with a block vector in $(\R^{d \times d})^\tau$, consisting of the $\R^{d\times d}$-valued blocks $A_t^{\mathrm{Cov}}$. When emphasizing this viewpoint, we write $A_{0:T}^{\mathrm{Cov}}$ rather than $(A_t^{\mathrm{Cov}})_{t\in\T}$. Likewise, $a_{0:T}$ represents $(a_t)_{t \in \T}$. Furthermore, $A^M$ abbreviates the structural family $(A^M_t)_{t \in \T}$.
\end{remark}

\begin{remark}[Relation between mean and intercept]
While $A_{0:T}^\mathrm{Cov}$ is uniquely determined by $\mu$, the families $a_{0:T}$ and $A^M$ need not be. If $X_0=0$ for instance, $A_1^M$ can be chosen arbitrarily. However, for path laws satisfying (ACMS) with fixed family $A^M$, there is a one-to-one correspondence between the mean $m^\mu$ and the family $a_{0:T}$.
\end{remark}
The condition (ACMS) implies specific relations between the structural families and the unconditional means and covariances. The following lemma makes these relations explicit and provides a basis for characterizing the covariance structure of (ACMS) laws.
\begin{lemma}[Compatibility conditions]\label{ACMSnecessity}
Let $\mu \in \mathcal P_2(\mathbb R^{d \tau})$ satisfy (ACMS). Then, for every $t \in \T \setminus \{T\}$,
\begin{align}
    m^\mu_{t+1}
    &=
    a_{t+1}
    +
    A^M_{t+1}m^\mu_{0:t},
    \tag{1}
    \\[2pt]
    \Sigma^\mu_{t+1,0:t}
    &=
    A^M_{t+1}\Sigma^\mu_{0:t,0:t},
    \tag{2}
    \\[2pt]
    \Sigma^\mu_{t+1,t+1} &=
    A^M_{t+1} \Sigma^\mu_{0:t,0:t} (A^M_{t+1})^\top
    +
    A_{t+1}^{\mathrm{Cov}}.
    \tag{3}
\end{align}
\end{lemma}
\begin{proof}
An application of the tower property proves $\mathrm{(1)}$. Property $\mathrm{(2)}$ follows as, by the characterizing property of the conditional expectation,
\[
\Sigma^\mu_{t+1,0:t}=\mathrm{Cov}[\E[X_{t+1}| X_{0:t}],X_{0:t}]
=\mathrm{Cov}[a_{t+1}+A^M_{t+1} X_{0:t},X_{0:t}]
=A^M_{t+1}\Sigma^\mu_{0:t,0:t}.
\]
Finally, decomposing $X_{t+1}=\bigl(X_{t+1} - \E[X_{t+1} | X_{0:t}]\bigr) + \E[X_{t+1} | X_{0:t}]$, using the defining property of an (ACMS) law, and the bilinearity of the covariance, establishes $\mathrm{(3)}$.
\end{proof}

For brevity, we write $\operatorname{diag}(A_{0:T}^{\mathrm{Cov}}):=\operatorname{diag}(A_0^{\mathrm{Cov}},\ldots,A_{T}^{\mathrm{Cov}})$ for the block-diagonal matrix with blocks $A_{0:T}^{\mathrm{Cov}}$. We also use this notation for other families of matrices.

\begin{lemma}[Structural families determine mean and covariance]\label{SufficientACMS}
For any structural families $(a_t)_{t \in \T}$, $(A^M_t)_{t \in \T}$, $(A^\mathrm{Cov}_t)_{t \in \T}$ with $a_t \in \R^d$, $A^M_t \in \R^{d \times dt}$, and $A^\mathrm{Cov}_t \in \mathbb{S}_+^{d}$, there exists a unique pair $(m,\Sigma) \in \R^{d \tau} \times \mathbb{S}_+^{d \tau}$ satisfying $m_0=a_0$, $\Sigma_{0,0}=A^\mathrm{Cov}_0$, and conditions $\mathrm{(1)}$-$\mathrm{(3)}$ of Lemma~\ref{ACMSnecessity}. Further, there is a matrix $U =U(A^M) \in \R^{d\tau \times d\tau}$, depending only on $A^M$, such that
\[
{\Sigma} = U \operatorname{diag}\left(A_{0:T}^{\mathrm{Cov}}\right) U^\top =: \Sigma \left(A^M,A^\text{Cov}_{0:T}\right).
\]
Moreover, $U$ is lower-triangular with identity diagonal blocks, and hence is invertible. In particular, $\Sigma \succ 0$ is positive definite if and only if all entries in $A_{0:T}^{\mathrm{Cov}}$ are.
\end{lemma}
\begin{proof}
The mean $m$ is uniquely constructed inductively; using $m_0=a_0$ and $\mathrm{(1)}$ in Lemma~\ref{ACMSnecessity}. We also establish the structure of $\Sigma$ inductively. At $t=0$, it holds that  $\Sigma_{0,0}=\mathrm{diag}(A^\text{Cov}_0)=A^\text{Cov}_0$. Now assume that at $t\in \T \setminus \{T\}$, there is an invertible, lower-triangular $U_t \in \R^{d(t+1) \times d (t+1)}$ with $\Sigma_{0:t,0:t} = U_t \operatorname{diag} \left( A_0^{\mathrm{Cov}}, \ldots, A_{t}^{\mathrm{Cov}} \right) U_t^\top$. By $\mathrm{(2)}$ and $\mathrm{(3)}$ in Lemma~\ref{ACMSnecessity},
\begin{align*}
\Sigma_{0:t+1,0:t+1}
=
\begin{pmatrix}
I & 0\\
A_{t+1}^M & I
\end{pmatrix}
\begin{pmatrix}
\Sigma_{0:t,0:t} & 0\\
0 & A_{t+1}^{\mathrm{Cov}}
\end{pmatrix}
\begin{pmatrix}
I & (A_{t+1}^M)^\top\\
0 & I
\end{pmatrix}.
\end{align*}
Applying the induction hypothesis to $\Sigma_{0:t,0:t}$ yields the decomposition, where we set $U=U_T$. The product of lower-triangular matrices with identity diagonal blocks retain this structure. The positive definiteness characterization follows by invertibility of $U$.
\end{proof}

\subsection{Adapted Gelbrich bound}
To obtain a lower bound on the adapted Wasserstein-$2$ distance for non-Gaussian laws in terms of their means and covariances, we use the adapted Gelbrich bound of \cite{GunasingamWong2026}. This bound applies under the following martingale difference condition, which we will show is satisfied by every (ACMS) law.

\begin{definition}[Martingale difference condition]
Let $\mu \in \cP_2(\R^{d \tau})$, $L:=\cC_{\min}(\Sigma^\mu)$, and $\epsilon:=L^\ominus(X-m^\mu)$. Then $\mu$ satisfies the \emph{martingale difference condition} if, for all $t \in \T \setminus \{T\}$,
\[
\E[\epsilon_{t+1} | X_{0:t}]=0.
\]
\end{definition}

Although formulated in terms of $\varepsilon$, this condition admits an equivalent characterization in terms of the conditional means of the original process. The following result establishes this equivalence and shows, in particular, that every (ACMS) law satisfies the martingale difference condition. Hence, assuming (ACMS) also ensures that the adapted Gelbrich bound is applicable, by \cite[Thm 7.5]{GunasingamWong2026}.
\begin{lemma}\label{MDCiffACM}
A law $\mu \in \cP_2(\R^{d \tau})$ satisfies the martingale difference condition if and only if for all $t \in \T \setminus\{T\}$, there exist $a_{t+1}\in \R^d, A^{\text{M}}_{t+1}\in \R^{d\times d(t+1)}$ such that for $\mu$-almost every $x_{0:t}$, the mean of $\mu_{x_{0:t}}$ can be written as
\begin{equation}\label{ConditionalMeanAffine}
m^{\mu_{x_{0:t}}} = A^{\text{M}}_{t+1} x_{0:t} + a_{t+1}.
\end{equation}
\end{lemma}
\begin{proof}
Assume first that the martingale difference condition holds. Using that $X-m^\mu=L\epsilon$ and taking expectation, we obtain
\[
\E_\mu[X_{t+1}|X_{0:t}]=m^\mu_{t+1} + L_{t+1,0:t} \epsilon_{0:t} + L_{t+1,t+1} \E_\mu[\epsilon_{t+1} |X_{0:t}].
\]
The last term vanishes by assumption. This implies \eqref{ConditionalMeanAffine}, as $\epsilon_{0:t}=L_{0:t,0:t}^\ominus (X_{0:t}-m^\mu_{0:t})$.

Now assume that \eqref{ConditionalMeanAffine} holds. Note that $L L^\ominus v=v$ holds for all $v \in \image(L)$,\footnote{If $La=v$, then $L L^\ominus v = L L^\ominus L a = L P_{\cI}a = L a =v$.} and thus $L\epsilon = LL^{\ominus}(X-m^\mu)=X-m^\mu$. Consequently, $X_{t+1}-m^\mu_{t+1} = L_{t+1,0:t}\epsilon_{0:t} + L_{t+1,t+1}\epsilon_{t+1}$ and hence
\begin{align}
\E_\mu[X_{t+1}|X_{0:t}] &= m^\mu_{t+1} + L_{t+1,0:t} \epsilon_{0:t} + L_{t+1,t+1} \E_\mu[\epsilon_{t+1}|X_{0:t}] \nonumber\\ &= m^\mu_{t+1} + L_{t+1,0:t} L_{0:t,0:t}^\ominus (X_{0:t} - m^\mu_{0:t}) + L_{t+1,t+1} \E_\mu[\epsilon_{t+1}|X_{0:t}]. \label{NewEQnA}
\end{align}
The condition in \eqref{ConditionalMeanAffine} implies the compatibility relations
\[
m^\mu_{t+1}
=
A^M_{t+1}m^\mu_{0:t}+a_{t+1},
\qquad
L_{t+1,0:t}
=
A^M_{t+1}L_{0:t,0:t}.
\]
This can be seen from Properties $\mathrm{(1)}$ and $\mathrm{(2)}$ in Lemma~\ref{ACMSnecessity}, whose proof did not use the conditional covariance assumption in (ACMS), using that $L$ is a Cholesky factor of $\Sigma^\mu$, and the defining property of the chronological inverse. Moreover, $X_{0:t}-m^\mu_{0:t}\in\operatorname{Im}(L_{0:t,0:t})$ since for any $v \in \image(L_{0:t,0:t})^\perp$,
\[
\mathrm{Var}_\mu[v^\top(X_{0:t}-m_{0:t}^\mu)] = v^\top \Sigma_{0:t,0:t}^\mu v = (L_{0:t,0:t}^\top v)^\top(L_{0:t,0:t}^\top v)=0.
\]
This implies that $L_{0:t,0:t}L^\ominus_{0:t,0:t}\bigl(X_{0:t}-m^\mu_{0:t}\bigr)=X_{0:t}-m^\mu_{0:t}$. Therefore,
\[
m^\mu_{t+1}
+
L_{t+1,0:t}L^\ominus_{0:t,0:t}
\bigl(X_{0:t}-m^\mu_{0:t}\bigr) =
m^\mu_{t+1}
+
A^M_{t+1}L_{0:t,0:t}L^\ominus_{0:t,0:t}
\bigl(X_{0:t}-m^\mu_{0:t}\bigr)
=
A^M_{t+1}X_{0:t}+a_{t+1}.
\]
Hence the term $L_{t+1,t+1} \E_\mu[\epsilon_{t+1}|X_{0:t}]$ in \eqref{NewEQnA} must vanish. This implies that $\E_\mu[\epsilon_{t+1}|X_{0:t}]=0$, by a case distinction for each index $s\in\{ 1,\ldots,d\}$. If $(L_{t+1,t+1})_{s,s} >0$, we multiply by $(L_{t+1,t+1}^\ominus)_{s,1:d}$ from the left to prove that $(\E_\mu[\epsilon_{t+1}|X_{0:t}])_s=0$. Otherwise, because of the definition of $L_{t+1,t+1}^\ominus$, the entry $(\epsilon_{t+1})_s$ is $0$ anyway. This proves that the martingale difference condition holds, and concludes the proof.
\end{proof}

\subsection{Decomposition of the adapted Bures-Wasserstein distance}
By Lemma~\ref{MDCiffACM}, every path law satisfying (ACMS) also satisfies the martingale difference condition required for the adapted Gelbrich bound in \cite[Thm 7.5]{GunasingamWong2026}. This implies the next result, a lower bound on the adapted Wasserstein-$2$ distance between (ACMS) laws in terms of their means and covariances. 

\begin{theorem}[Adapted Gelbrich lower bound]\label{GelbrichBoundACM}
Let $\mu, \nu \in \mathcal{P}_2(\R^{d \tau})$ satisfy (ACMS). Then
\begin{equation}\label{AW2GelbrichBound}
\AW^2_2(\mu,\nu) \geq \|m^\mu - m^\nu\|^2_2 + D^2_{ABW}(\Sigma^\mu,\Sigma^\nu),
\end{equation}
with $\Sigma^\mu=\Sigma(A^M,A^\mathrm{Cov}_{0:T})$ and $\Sigma^\nu=\Sigma(B^M,B^\mathrm{Cov}_{0:T})$. Equality holds when $\mu$ and $\nu$ are Gaussian.
\end{theorem}

\begin{remark}
Note that for every (ACMS) law with structural families $a_{0:T}$, $A^M$, $A^\mathrm{Cov}_{0:T}$, one can find a Gaussian counterpart with the same structural coefficients, namely $\cN(m,\Sigma)$, with $m$ and $\Sigma$ obtained as in Lemma~\ref{SufficientACMS}.
\end{remark}

The adapted Gelbrich bound in \eqref{AW2GelbrichBound} involves $D_{\mathrm{ABW}}$ evaluated on full-horizon covariance matrices. For the filtering problem that we will study in Section \ref{DRKFsection}, it is useful to express the latter in terms of the conditional covariances. The next result provides such a tractable decomposition on (ACMS) laws. In what follows, we denote by $U^x=U(A^M)$ the matrix constructed in Lemma~\ref{SufficientACMS} from $A^M$, and by $U^y=U(B^M)$ that from $B^M$.

\begin{theorem}\label{GelbrichBoundACMStructure}
Let $\Sigma_1=\Sigma(A^M,A^\mathrm{Cov}_{0:T})$ and $\Sigma_2=\Sigma(B^M,B^\mathrm{Cov}_{0:T})$. Then
\[
D^2_{ABW}(\Sigma_1,\Sigma_2) = \sum_{s=0}^{T}
\left[
\Tr(P_{s}A_s^{\mathrm{Cov}})
+ \Tr(Q_{s}B_s^{\mathrm{Cov}}) 
\! - \!2\Tr\!\left(\!\!
\left(\!
(R_{s}^{\top}A_s^{\mathrm{Cov}}R_{s})^{\frac12}
B_s^{\mathrm{Cov}}
(R_{s}^{\top}A_s^{\mathrm{Cov}}R_{s})^{\frac12}\!
\right)^{\frac12}\!
\right)\!
\right],
\]
for $P_t, Q_t \in \mathbb{S}^d_{++}$, and $R_t \in \R^{d \times d}$ given by
\[
P_t = \sum_{j=t}^T (U^x_{j,t})^\top U^x_{j,t}, \quad
Q_t = \sum_{j=t}^T (U^y_{j,t})^\top U^y_{j,t},
\quad
R_t = \sum_{j=t}^T(U^x_{j,t})^\top (U^y_{j,t}), \quad t \in \T.
\]
\end{theorem}
\begin{proof}
Note first that for $L=\cC_{\min}(\Sigma_1)$ and $M=\cC_{\min}(\Sigma_2)$, their minimal Cholesky factors are given by
\begin{equation}\label{1stProofstep}
L = U^x \mathrm{diag}\left(\cC_{\min}(A^\mathrm{Cov}_0), \ldots, \cC_{\min} (A^\mathrm{Cov}_T)\right),
\qquad
M = U^y \mathrm{diag}\left(\cC_{\min}(B^\mathrm{Cov}_0), \ldots, \cC_{\min}(B^\mathrm{Cov}_T)\right).
\end{equation}
This follows from the characterizing properties in Lemma~\ref{MinimalCholeskyFactor}, since both matrices are lower triangular with nonnegative diagonal entries, and any zero diagonal entry corresponds to a zero column in the block-diagonal factor, which remains zero under left multiplication.

Now we turn to investigating every term in Definition~\ref{AdaptedBuresWassersteinD} individually. First,
\begin{equation}\label{2ndProofstep}
\|L\|_F^2 = \sum_{j=0}^T \|L_{j, 0:j}\|_F^2 = \sum_{j=0}^T \sum_{t=0}^j \|L_{j, t}\|_F^2 = \sum_{t=0}^T \sum_{j=t}^T \Tr\left((U^x_{j,t})^\top U^x_{j,t} A^\mathrm{Cov}_t \right) = \sum_{t=0}^T \Tr\left( P_t A^\mathrm{Cov}_t \right),
\end{equation}
since $L_{j,t}=U^x_{j,t}\cC_{\min}(A^\mathrm{Cov}_t)$, $P_t = \sum_{j=t}^T (U^x_{j,t})^\top U^x_{j,t}$, and by the linearity of the trace. An analogous calculation shows that $\|M\|_F^2 = \sum_{t=0}^T \Tr\left( Q_t B^\mathrm{Cov}_t \right)$.

Now, recall that every real square matrix $A$ admits a polar decomposition $A=U(A^\top A)^{\frac12}$ with $U$ orthogonal. Hence, for any matrix $B$, the two products $ABA^\top$ and $(A^\top A)^{\frac12} B (A^\top A)^{\frac12}$ have the same spectrum. Since, for any $t \in \T$, $(L^{\top} M)_{t,t}= \sum_{j=t}^T (L_{j,t})^\top M_{j,t}$, we have that
\begin{align}
\sum_{i = 1}^d \sigma_i((L^{\top} M)_{t,t})
&=
\sum_{i = 1}^d \sigma_i \Bigl( \cC_{\min}(A^\mathrm{Cov}_t)^\top \bigl( \sum_{j=t}^{T} (U^x_{j,t})^\top U^y_{j,t} \bigr) \cC_{\min}(B^\mathrm{Cov}_t) \Bigr)\nonumber\\
&=
\sum_{i = 1}^d \sqrt{\lambda_i \left( [ R^\top_t A^\mathrm{Cov}_t R_t ]^{\frac12} B^\mathrm{Cov}_t [ R^\top_t A^\mathrm{Cov}_t R_t ]^{\frac12} \right)} \nonumber\\
&= \Tr\left( \bigl([ R^\top_t A^\mathrm{Cov}_t R_t ]^{\frac12} B^\mathrm{Cov}_t [ R^\top_t A^\mathrm{Cov}_t R_t ]^{\frac12} \bigr)^{\frac12} \right),\label{3rdProofstep}
\end{align}
where \eqref{3rdProofstep} uses that $\lambda_i\bigl(C^\frac12\bigr)=\sqrt{\lambda_i(C)}$ for any $C \succeq 0$. Substituting \eqref{1stProofstep}, \eqref{2ndProofstep}, and \eqref{3rdProofstep} into the defining formula for $D_{ABW}$ in Definition~\ref{def:DABW} completes the proof.
\end{proof}

\begin{remark}\label{DecompositionCoefficients:AMBMEqual}
The case $A^M=B^M$ is particularly relevant to our robust filtering problem, where all laws in the ambiguity set share the nominal conditional-mean structure. In this case, it follows that $U^x=U^y=U$, and hence $P_t=Q_t=R_t = \sum_{j=t}^T U_{j,t}^\top U_{j,t} \succ 0$ for all $t \in \T$, since $U_{t,t}=I_d \succ 0$ by Lemma \ref{SufficientACMS}. As a consequence, $R_t^\top A_t^{\mathrm{Cov}}R_t\succ0$ if and only if $A_t^{\mathrm{Cov}} \succ 0$, which will be useful in the proof of Theorem~\ref{UniqueThm}, where it ensures the positive definiteness needed in the covariance perturbation argument.
\end{remark}

\section{Distributionally robust Kalman filter}\label{DRKFsection}
In this section, we formulate and analyze the distributionally robust filtering problem. We consider uncertainty in the full-horizon noise law, modeled by an adapted Wasserstein-$2$ ball around the nominal law. The ambiguity set is restricted to laws satisfying (ACMS) and preserving the nominal mean and conditional-mean structure. Our objective is to find a causal estimator that minimizes the worst-case cumulative mean squared error.

Assuming a nondegenerate Gaussian nominal law, we establish the existence of a saddle point with an affine estimator and a Gaussian least-favorable law, show strong minimax duality, and establish uniqueness of the estimator and least-favorable covariance. We then reformulate the problem as a semidefinite program and develop an interior-point implementation with a computational complexity of $O(\tau^{3.5}\log(\tau))$ in the horizon $\tau$, under suitable conditions. Finally, we illustrate the proposed filter through two computational examples, one toy problem and a tracking problem.

\subsection{Problem formulation}
Define the $\R^n$-valued process $X=(X_t)_{t \in \T}$ and the $\R^m$-valued process $Y=(Y_t)_{t \in \T}$ via  the linear system
\begin{equation}\label{Kalman_reference_model_init}
\left\{
\begin{aligned}
X_{t} &= A_t X_{t-1} + W_t, && t\in \T\setminus\{0\},\qquad X_0=W_0,\\
Y_t &= C_t X_t + V_t, && t\in \T,
\end{aligned}
\right.
\end{equation}
where $(A_t)_{t \in \T \setminus \{0\}}$ and $(C_t)_{t \in \T}$ are given families of matrices in $\R^{n\times n}$ and $\R^{m\times n}$, respectively, and $Z:=(V_t;W_t)_{t \in \T}$ is an $\R^{d}$-valued noise process, with $d=m+n$. We think of $X$ as a state process whose value we are interested in, but can observe only indirectly through the measurements $Y$.
Regarding $X$, $Y$, and $Z$ as vectors in $\R^{n \tau}$, $\R^{m \tau}$, and $\R^{d \tau}$, respectively, we can rewrite the system \eqref{Kalman_reference_model_init} as
\begin{equation}\label{MxMyInUse}
\begin{cases}
X = M_X Z,\\
Y = M_Y Z,
\end{cases}
\end{equation}
with $M_X$ and $M_Y$ block-lower-triangular matrices in $\R^{n \tau \times d \tau}$ and $\R^{m \tau \times d \tau}$. Their diagonal blocks are given by $(M_X)_{t,t} = (0,I_n)$ and $(M_Y)_{t,t} = (I_m,C_t)$, while, for $s<t$,
\begin{equation}\label{EntryMxMy}
(M_X)_{t,s} = (0,A_t\cdots A_{s+1}), \qquad
(M_Y)_{t,s} = (0,C_t A_t\cdots A_{s+1}).
\end{equation}

At each time $t \in \T$, we aim to estimate $X_t$ through the observations $Y_0,\ldots,Y_t$ of the measurement to date, using some measurable function $\psi_t$, that is, via $\psi_t(Y_0,\ldots,Y_t)$. Correspondingly, we define a \emph{causal estimator} as a family $\psi=(\psi_t)_{t\in\T}$ of measurable maps $\psi_t:(\mathbb R^m)^{t+1}\to \mathbb R^n$. We denote the set of all causal estimators by $\cT_c$. Identifying $\psi$ with the stacked map $y\mapsto(\psi_t(y_{0:t}))_{t\in\T}$, we may view $\cT_c$ as the set of measurable maps $\R^{m\tau}\to\R^{n\tau}$ whose output $t$-block depends only on $y_{0:t}$. Its subset $\cT_c^\ell$ of linear, causal estimators, which consist only of linear maps, is then identified with the set of block-lower-triangular matrices $\psi_M\in\R^{n\tau\times m\tau}$, which can be represented by
\[
\psi_M =
\begin{pmatrix}
\psi_{0,0} & 0 & \cdots & 0\\
\psi_{1,0} & \psi_{1,1} & \ddots & \vdots\\
\vdots & \vdots & \ddots & 0\\
\psi_{T,0} & \psi_{T,1} & \cdots & \psi_{T,T}
\end{pmatrix},
\]
with $\psi_{t,s}\in\mathbb{R}^{n\times m}$.

Using the structural conditions introduced in Section~\ref{sect:ACMS}, we define the set of measures
\[
\cP_2^{\mathrm{(ACMS)}} := \left\{ \nu \in \cP_2(\R^{d\tau}) \; \mid \; \nu \text{ satisfies } \mathrm{(ACMS)} \right\}.
\]
For a structural family $A^M=(A^M_t)_{t \in \T }$ and a mean vector $m$, we denote by $\cP_2^{\mathrm{(ACMS)}}(A^M, m)$ the subset of $\cP_2^{\mathrm{(ACMS)}}$ collecting the laws that satisfy (ACMS) with structural family $A^M$ and mean $m$. Notably, this places no restriction on their structural families $A^\mathrm{Cov}_{0:T}$.
We build an ambiguity set for the law of $Z$, i.e. for the joint law of the noises, as an $\AW_2$-ball centered in a nominal law $\mu \in \cP_2^{\mathrm{(ACMS)}}$, and additionally requiring (ACMS) with the same structural family and mean of $\mu$. Our viewpoint is global-in-time, as the ambiguity is on the full-horizon noise distribution.

\begin{definition}[Ambiguity set]\label{DefGeneralAmbiguitySet}
Given a fixed structural family $A^M$, a mean $m$, a nominal law $\mu \in \cP_2^{\mathrm{(ACMS)}}(A^M, m)$ and a radius $\rho >0$, we define the ambiguity set as
\[
\cU_\rho(\mu) := \left\{ \nu \in \cP_2^{\mathrm{(ACMS)}}(A^M, m) \mid \AW_2(\mu,\nu) \le \rho \right\}.
\]
\end{definition}

Let us now state the problem we are interested in.
\begin{problem}[General game]\label{DRKF-Objective}
We consider the \emph{distributionally robust Kalman filtering problem}
\[
\inf_{\psi \in \cT_c} \; \sup_{\nu \in \cU_\rho(\mu)} \E_\nu [\|\psi(Y)-X\|_2^2],
\tag{P}
\]
where $\E_\nu$ denotes expectation when $Z\sim\nu$. A pair $(\psi^\star,\nu^\star) \in \cT_c \times \cU_\rho(\mu)$ solves $\mathrm{(P)}$ if $\psi^\star$ minimizes $\psi \mapsto \sup_{\nu \in \cU_\rho(\mu)} \E_\nu [\|\psi(Y)-X\|_2^2]$ and $\nu^\star$ maximizes $\nu \mapsto \E_\nu [\|\psi^\star(Y)-X\|_2^2]$, in which case we call $(\psi^\star,\nu^\star)$ a \emph{minimax optimal pair}.
\end{problem}

\begin{remark}[Saddle points are minimax optimal pairs]\label{SaddlePointSolRemark}
A different kind of solution to Problem~\ref{DRKF-Objective} one could look for is a \emph{saddle point} $(\psi^\star,\nu^\star) \in \cT_c \times \cU_\rho(\mu)$, i.e. a pair satisfying
\begin{equation}\label{Eq:SaddlePointProperty}
\E_\nu [\|\psi^\star(Y)-X\|_2^2]
\le
\E_{\nu^\star} [\|\psi^\star(Y)-X\|_2^2]
\le
\E_{\nu^\star} [\|\psi(Y)-X\|_2^2]
\end{equation}
for all $(\psi,\nu) \in \cT_c \times \cU_\rho(\mu)$. One can easily show that every saddle point $(\psi^\star,\nu^\star)$ is a minimax optimal pair. However, the converse need not hold for a general minimax problem; see e.g. \cite[p.7-8]{ZhangPoupartYu2022}.
\end{remark}

\subsection{Well-posedness of $\mathrm{(P)}$}
\emph{Standing assumption}. For the remainder of Section~\ref{DRKFsection}, we assume as nominal law for the noise
\[
\mu = \cN(m^\mu,\Sigma^\mu), \quad \Sigma^\mu \succ 0.
\]
For brevity, we write $\Sigma \left(B^\text{Cov}_{0:T}\right):=\Sigma\left(A^M,B^\text{Cov}_{0:T}\right)$ since the family $A^M$ is now fixed.

\subsubsection*{Finding saddle points of $\mathrm{(P)}$}
To solve our problem $\mathrm{(P)}$, we introduce an auxiliary, more tractable problem, by restricting to considering linear, causal estimators $\psi \in \cT_c^\ell$, and covariance matrices $\Sigma\in \mathbb{S}_+^{d\tau}$ with $\cN(m,\Sigma)\in\cU_\rho(\mu)$. We define the \emph{reduced ambiguity set} via the adapted Bures-Wasserstein distance as
\[
\cA_\rho := \left\{ B^\text{Cov}_{0:T} \in (\mathbb S_+^{d})^{\tau} \mid D_{\mathrm{ABW}}\bigl(\Sigma^\mu,\Sigma \bigl(B^\text{Cov}_{0:T}\bigr) \bigr) \leq \rho \right\}.
\]
By Lemma~\ref{SufficientACMS}, the map $B_{0:T}^{\mathrm{Cov}}\mapsto\Sigma(B_{0:T}^{\mathrm{Cov}})$ is linear and injective. We therefore identify $\cA_\rho$ with its image under this map and write $B^\text{Cov}_{0:T} \in \cA_\rho$ and $\Sigma(B^\text{Cov}_{0:T}) \in \cA_\rho$ interchangeably.

Furthermore, we consider a slight modification of the cost, defined as follows.
Given $\psi_M\in\cT_c^\ell$ and $a \in \R^{n\tau}$, consider the estimator $\psi(y):=\psi_M y+a \in \cT_c$. Then,
\[
\psi(Y)-X
=
T_\psi Z+a,
\]
with $T_\psi:=\psi_M M_Y-M_X$. Therefore, by defining $\mathcal R(\psi, \Sigma) := \Tr \bigl( T_\psi^\top T_\psi \Sigma\bigr)$, we obtain, for any $\nu \in \cP_2(\R^{d\tau})$,
\begin{align}
\E_\nu[\|\psi(Y)-X\|^2_2] &= \E_\nu \bigl[ \| T_\psi (Z-m^\nu) + T_\psi m^\nu + a \|^2_2 \bigr] \nonumber\\
&= \Tr \left( T_\psi^\top T_\psi \Sigma^\nu \right) + \E_\nu \left[ \| T_\psi m^\nu + a \|^2_2 \right] \nonumber\\
&=  \mathcal R(\psi, \Sigma^\nu) + \E_\nu \left[ \| T_\psi m^\nu + a \|^2_2 \right], \label{DecompositionAffine}
\end{align}
by cyclicity of the trace and the vanishing expectation of $(Z-m^\nu)$. This implies that both the $\inf_{a,\psi_M} \, \sup_{\nu \in \cU_\rho(\mu)}$ and the $\sup_{\nu \in \cU_\rho(\mu)} \, \inf_{a,\psi_M}$ problems with cost $\E_\nu[\|\psi(Y)-X\|^2_2]$ reduce to the respective ones with cost $\cR(\psi,\Sigma^\nu)$ and on $\cT_c^\ell$. Indeed, note that the mean is fixed, as $m^\nu=m^\mu$ for all $\nu\in\cU_\rho(\mu)$, hence the minimization over $a$ decouples and is attained at $-T_\psi m^\mu$, leaving a cost depending on $\nu$ only through $\Sigma^\nu$. So we reduced to the following formulation of the problem.

This yields the following reduced formulation of $(\mathrm{P})$ restricted to affine causal estimators. Lemma~\ref{LiftLemma} below shows that any saddle point of the reduced game can be lifted to a saddle point of $(\mathrm{P})$.

\begin{problem}[Reduced game]\label{pr.rg}
We define the \emph{reduced game} as the problem
\[
\inf_{\psi \in \cT_c^\ell} \, \sup_{\Sigma \in \cA_\rho} \, \cR(\psi,\Sigma).
\tag{$\mathrm{P}_{r}$}
\]
\end{problem}

\begin{lemma}[Lifting Lemma]\label{LiftLemma}
Let $(\psi_M^\star,\Sigma^\star)\in\cT_c^\ell\times\cA_\rho$ be a saddle point of the reduced game $\mathrm{(P_r)}$. Define
\begin{equation}\label{Eq:LiftPair}
\nu^{\star}:=\nu^{\Sigma^\star}:=\cN(m,\Sigma^\star)\in\cU_\rho(\mu),
\quad \text{ and }\quad
\psi^\star(y):=\psi_M^\star y -T_{\psi^\star}m\in\cT_c.
\end{equation}
Then, $(\psi^\star,\nu^{\star})$ is a saddle point of the general game $\mathrm{(P)}$.
\end{lemma}
\begin{proof}
Using the argument prior to the introduction of Problem~\ref{pr.rg}, without restriction we assume that $m^\mu=0$. We verify that, for all $\psi \in \cT_c$ and $\nu \in \cU_\rho(\mu)$,
\begin{equation}\label{Eq:SaddlePointIneqCube}
\mathbb E_{\nu}\bigl[\|\psi^\star(Y)-X\|_2^2\bigr]
\le
\mathbb E_{\nu^\star}\bigl[\|\psi^\star(Y)-X\|_2^2\bigr]
\le
\mathbb E_{\nu^\star}\bigl[\|\psi(Y)-X\|_2^2\bigr].
\end{equation}
Since $\psi^\star$ is linear, the first inequality is equivalent to $\cR(\psi^\star,\Sigma^\nu) \le \cR(\psi^\star,\Sigma^\star)$. As $\nu \in \cU_\rho(\mu)$ implies $\Sigma^\nu \in \cA_\rho$ by Theorem~\ref{GelbrichBoundACM}, this inequality holds since $(\psi^\star,\Sigma^\star)$ is a saddle point of $\mathrm{(P_r)}$. This in turn implies that $\mathbb E_{\nu^\star}\left[\|\psi^\star(Y)-X\|_2^2\right] \le \inf_{\psi \in \cT_c^{\ell}} \mathbb E_{\nu^\star}\left[\|\psi(Y)-X\|_2^2\right]$. The second inequality in \eqref{Eq:SaddlePointIneqCube} will then follow once we show that
\begin{equation}\label{Eq:InfSimplifies}
\inf_{\psi \in \cT_c^{\ell}} \mathbb E_{\nu^\star}\left[\|\psi(Y)-X\|_2^2\right]
=
\inf_{\psi \in \cT_c} \mathbb E_{\nu^\star}\left[\|\psi(Y)-X\|_2^2\right].
\end{equation}
In order to show \eqref{Eq:InfSimplifies}, note that
\[
\inf_{\psi \in \cT_c} \mathbb E_{\nu^\star}\left[\|\psi(Y)-X\|_2^2\right]
=
\inf_{\psi \in \cT_c} \sum_{t=0}^T \mathbb E_{\nu^\star}\left[\|\psi_t(Y_{0:t})-X_t\|_2^2\right]
=
\sum_{t=0}^T \inf_{\psi_t} \mathbb E_{\nu^\star}\left[\|\psi_t(Y_{0:t})-X_t\|_2^2\right].
\]
As $\nu^\star$ is centered Gaussian, the conditional expectation $\E_{\nu^\star}\bigl[X_t \mid Y_{0:t}\bigr]$ is linear in $Y_{0:t}$. Thus, each infimum is a minimum and attained on $\cT_c^\ell$ already. This proves \eqref{Eq:InfSimplifies}. 
\end{proof}

\subsubsection*{Affine-Gaussian saddle point existence}\label{SectionSPExistence}
\begin{theorem}[Existence of a saddle point for the reduced game]\label{ExistenceReducedGameSP}
There exists a saddle point $(\psi^\star_M,\Sigma^\star)\in\cT_c^\ell\times\cA_\rho$ for the reduced game $\mathrm{(P_r)}$.
\end{theorem}
\begin{proof}
We want to apply Proposition~\ref{Saddle-Point-Theorem} with $\mathcal A=\cT_c^\ell$, $\mathcal B=\cA_\rho$, and $f = \cR$. Thus, we need to check that all conditions are satisfied. First note that, for $Q\succ0$ and $D\succeq0$, the map $B \mapsto \Tr(Q B) - 2\Tr \bigl((D B D)^{1/2} \bigr)$ is convex, continuous, and coercive, and thus so is the map $B^\mathrm{Cov}_{0:T} \mapsto D_{\mathrm{ABW}}^2\bigl(\Sigma^\mu,\Sigma (B^\mathrm{Cov}_{0:T})\bigr)$, as can be seen from the decomposition in Theorem~\ref{GelbrichBoundACMStructure}. As $\cA_\rho$ is a sublevel set of the latter map, it is convex and compact, being closed and bounded. It is also nonempty, as it contains the nominal parametrization. 
Moreover, recall that we identify $\cT_c^\ell$ with the  set of block-lower-triangular $\R^{n \tau \times m \tau}$-matrices, and hence it is nonempty, closed and convex.

Continuity of $\mathcal R$ holds as it is a composition of continuous functions. $\mathcal R(\psi_M,\Sigma)$ is linear in $\Sigma$, hence concave. Convexity in $\psi_M$ is evident from the equality $\mathcal R(\psi_M,\Sigma) = \bigl\|T_\psi \Sigma^{1/2}\bigr\|_F^2$.
Finally, as $\rho>0$, there is a matrix $\overline \Sigma \in \cA_\rho \, \cap \, (\mathbb{S}_{++}^{d})^{\tau}$. Set $\overline \gamma := \cR(0, \overline \Sigma)$ and consider the sublevel set $\left\{\psi_M \in \cT_c^{\ell} : \cR(\psi_M,\overline \Sigma) \leq \overline \gamma \right\}$. This is nonempty as it contains $\psi_M=0$, and closed since $\cR(\cdot,\overline \Sigma)$ is continuous. Since $\mathrm{ker}(M_Y^\top) = \{0\}$ and $\overline \Sigma \succ 0$, the term $\Tr \left( M_Y \overline \Sigma M_Y^\top\psi_M^\top \psi_M \right)$ grows like $\|\psi_M\|_F^2$ as $\psi_M \to \infty$. We expand
\[
\cR(\psi_M, \overline \Sigma)
=
{\Tr \bigl( M_Y \overline \Sigma M_Y^\top\psi_M^\top \psi_M \bigr)}
-
2 \Tr \bigl( (\psi_M M_Y)^\top M_X \overline \Sigma \bigr)
+
\Tr \bigl( M_X^\top M_X \overline \Sigma \bigr).
\]
By the quadratic growth of the first term, this shows coervicity of $\cR(\cdot,\bar \Sigma)$, and hence boundedness of the sublevel set. We are therefore in a position to apply Proposition~\ref{Saddle-Point-Theorem}, which guarantees existence of a saddle point.
\end{proof}

Thanks to Lemma~\ref{LiftLemma}, we have the following immediate consequence of Theorem~\ref{ExistenceReducedGameSP}.

\begin{corollary}[General game saddle point existence]\label{GeneralGameExistence}
There exists a saddle point $$(\psi^\star,\nu^\star)\in\cT_c\times \left(U_\rho(\mu)\cap\cN(\R^{d\tau})\right)$$ for the general game $\mathrm{(P)}$ with $\psi^\star$ affine.
\end{corollary}

\subsection{Strong duality}
We now introduce the dual problem to (P).
\begin{problem}[General dual game]\label{DualGeneralGame}
We define the \emph{dual general game} as the problem
\[
\sup_{\nu \in \cU_\rho(\mu)} \; \inf_{\psi \in \cT_c} \E_\nu [\|\psi(Y)-X\|_2^2].
\tag{D}
\]
We say that a pair $(\psi^\star,\nu^\star) \in \cT_c \times \cU_\rho(\mu)$ solves $\mathrm{(D)}$, or that it is a \emph{maximin optimal pair}, if $\nu^\star$ maximizes $\nu \mapsto \inf_{\psi \in \cT_c} \E_\nu [\|\psi(Y)-X\|_2^2]$ and $\psi^\star$ minimizes $\psi \mapsto \E_{\nu^\star} [\|\psi(Y)-X\|_2^2]$.
\end{problem}

Classical \emph{weak duality}  (D)$\leq$(P) clearly holds, i.e.
\begin{equation}\label{RemWeakDuality}
\sup_{\nu \in \cU_\rho(\mu)} \; \inf_{\psi \in \cT_c} \, \E_\nu [\|\psi(Y)-X\|_2^2]
\leq
\inf_{\psi \in \cT_c} \; \sup_{\nu \in \cU_\rho(\mu)} \, \E_\nu [\|\psi(Y)-X\|_2^2].
\end{equation}

Moreover, the saddle point from Corollary~\ref{GeneralGameExistence} is a solution to $\mathrm{(P)}$ as well as to $\mathrm{(D)}$; see again e.g. \cite[p.7-8]{ZhangPoupartYu2022}. Thanks to this, we can show strong duality.

\begin{corollary}[Strong duality]\label{MinimaxDual}
It holds that $\mathrm{(P)}=\mathrm{(D)}$, i.e.
\[
\inf_{\psi \in \cT_c} \; \sup_{\nu \in \cU_\rho(\mu)} \, \E_\nu [\|\psi(Y)-X\|_2^2] = \sup_{\nu \in \cU_\rho(\mu)} \; \inf_{\psi \in \cT_c} \, \E_\nu [\|\psi(Y)-X\|_2^2].
\]
\end{corollary}
\begin{proof}
Corollary~\ref{GeneralGameExistence} ensures existence of a saddle point $(\psi^\star,\nu^\star) \in \cT_c \times \cU_\rho(\mu)$ for (P). By definition, the latter satisfies
\[
\E_\nu [\|\psi^\star(Y)-X\|_2^2]
\le
\E_{\nu^\star} [\|\psi^\star(Y)-X\|_2^2]
\le
\E_{\nu^\star} [\|\psi(Y)-X\|_2^2]
\]
for all $(\psi,\nu) \in \cT_c \times \cU_\rho(\mu)$. Taking the supremum over $\nu\in\cU_\rho(\mu)$, the infimum over $\psi\in\cT_c$, and then upper and lower bounding by the respective inf-sup and sup-inf term, yields the converse inequality to weak duality.
\end{proof}

As a tractable counterpart to the general dual game, we introduce the analogue in the reduced setting.

\begin{problem}[Reduced dual game]
The \emph{reduced dual game} is the problem
\[
\sup_{\Sigma \in \cA_\rho} \; \inf_{\psi \in \cT_c^\ell} \cR(\psi,\Sigma).
\tag{$\mathrm{D_r}$}
\]
\end{problem}
The same line of argument yields strong duality in the reduced setting.
\begin{corollary}[Reduced strong duality]\label{MinimaxDualRed}
It holds that $\mathrm{(P_r)}=\mathrm{(D_r)}$, i.e.
\[
\inf_{\psi \in \cT_c^\ell} \; \sup_{\Sigma \in \cA_\rho} \, \cR(\psi,\Sigma) = \sup_{\Sigma \in \cA_\rho} \; \inf_{\psi \in \cT_c^\ell} \, \cR(\psi,\Sigma).
\]
As a consequence, we have equivalence of all problems, $\mathrm{(P)}=\mathrm{(P_r)}=\mathrm{(D_r)}=\mathrm{(D)}$.
\end{corollary}
\begin{remark}\label{covariance}
Let $\Sigma = \Sigma\bigl(B_{0:T}^\mathrm{Cov}\bigr)$ with $B_{0:T}^\mathrm{Cov} \in (\mathbb{S}_+^{d})^\tau$. By \eqref{MxMyInUse} and Lemma~\ref{SufficientACMS},
\begin{equation}\label{Eqn:SigmaXY}
{\Sigma}_{(X;Y),(X;Y)}
=
\mathrm{Cov}\left[\begin{pmatrix}M_X\\M_Y\end{pmatrix}Z \right]
=
\begin{pmatrix}
M_X\\
M_Y
\end{pmatrix}
U
\operatorname{diag}\left(B_{0:T}^{\mathrm{Cov}}\right)
U^{\top}
\begin{pmatrix}
M_X\\
M_Y
\end{pmatrix}^{\top}.
\end{equation}
This implies ${\Sigma}_{X_t,Y_{0:t}} = (M_X)_{t,0:T} U \operatorname{diag}\left(B_{0:T}^{\mathrm{Cov}}\right) U^{\top} \bigl[(M_Y)_{0:t,0:T}\bigr]^{\top}$, and similar relations hold for ${\Sigma}_{X_t,X_t}$ and ${\Sigma}_{Y_{0:t},Y_{0:t}}$.
\end{remark}

\begin{remark}\label{RewriteDrGaussianConditional}
One crucial advantage of $\mathrm{(D_r)}$ is its tractability, as it allows the following rewrite. For $\Sigma \succeq 0$, let $\gamma^\Sigma = \cN(0,\Sigma)$ denote the centered Gaussian noise law with covariance $\Sigma$. By \eqref{DecompositionAffine}, for every $\psi \in \cT_c^\ell$ we have
\[
\cR(\psi,\Sigma) = \E_{\gamma^\Sigma}[\| \psi(Y)-X \|_2^2].
\]
Since $(X_t,Y_{0:t})$ is jointly Gaussian and centered under $\gamma^\Sigma$, the inner infimum is attained at each time $t \in \T$ by $\psi_t(Y_{0:t})={\E_{\gamma^\Sigma}[X_t\mid Y_{0:t}]}$. Applying Lemma \ref{ConditionalGaussian}, we hence obtain
\begin{align}
\mathrm{(D_r)}&=
\max_{\Sigma \in \cA_\rho} \; \min_{\psi \in \cT^{\ell}_c} \E_{\gamma^{\Sigma}} [\|\psi(Y)-X\|_2^2] \nonumber \\
&=\max_{\Sigma \in \cA_\rho} \; \sum_{t=0}^{T} \Tr({\Sigma}_{X_t, X_t} - {\Sigma}_{X_t, Y_{0:t}}
{\Sigma}_{Y_{0:t}, Y_{0:t}}^\dagger {\Sigma}_{Y_{0:t}, X_t}). \label{Eqn:RewriteDrGaussianConditional}
\end{align}
\end{remark}

\subsection{Uniqueness of the solution}

In this section we show that the saddle point $(\psi^\star, \nu^{\Sigma^\star})$ we constructed in Section~\ref{SectionSPExistence} is unique in the following sense.

\begin{theorem}[Uniqueness of the solution to the general game]\label{UniqueThm}
Consider the lift $(\psi^\star, \nu^{\Sigma^\star})$ constructed in \eqref{Eq:LiftPair}. Then, $\psi^\star$ is the unique outer minimizer of $\mathrm{(P)}$, up to Lebesgue-almost everywhere equality, and $\Sigma^\star$ the unique outer maximizer of $\mathrm{(D_r)}$.
\end{theorem}
\begin{proof}
Let $B^{\mathrm{Cov}\star}_{0:T}$ be a maximizer of the outer part of $\mathrm{(D_r)}$ which exists by Theorem~\ref{ExistenceReducedGameSP}. We first prove that $\Sigma(B^{\mathrm{Cov}\star}_{0:T}) \succ 0$, which is equivalent to $\lambda_{\min}(B^{\mathrm{Cov}\star}_j) > 0$ for all $j \in \T$. Toward a contradiction, assume there is a time $r \in \T$ with $\lambda_{\min}(B^{\mathrm{Cov}\star}_r)=0$. We write $E^r$ for the family that has $I_d$ in the time-$r$ block-entry, and $0$ in the others. For $\varepsilon > 0$, we define $B^{\mathrm{Cov}}_{\varepsilon,r}:=B^{\mathrm{Cov} \star}_{0:T}+\varepsilon E^r$.

First, we show that for $\varepsilon >0$ sufficiently small, $B^{\mathrm{Cov}}_{\varepsilon,r}$ is still feasible, i.e., remains in the ambiguity set. For $W:=\bigl(R_r^\top A^\mathrm{Cov}_{r} R_r\bigr)^{1/2}\succ0$, using the decomposition of $D^2_{ABW}$ from Theorem~\ref{GelbrichBoundACMStructure}, we have
\begin{align}
&D^2_{\mathrm{ABW}}\bigl(\Sigma^\mu,\Sigma(B^{\mathrm{Cov}}_{\varepsilon,r})\bigr)
-
D^2_{\mathrm{ABW}}\bigl(\Sigma^\mu,\Sigma(B^{\mathrm{Cov}\star}_{0:T})\bigr)
\nonumber \\
&=
\varepsilon \Tr(Q_r) -2
\Tr \left(
\left( W B^{\mathrm{Cov} \star}_{r} W + \varepsilon W^2 \right)^{1/2} - \left( W B^{\mathrm{Cov} \star}_{r} W \right)^{1/2} \right). \label{EQ14}
\end{align}
For $a:=\lambda_{\min}(W^2)>0$, it holds that $W^2 \succeq a I_d$ in Loewner order. Using the monotonicity of the square-root on $\mathbb{S}_+^{d}$,
\[
\Tr \left( \left(
W B^{\mathrm{Cov} \star}_{r} W + \varepsilon W^2 \right)^{1/2} \right)  \geq
\Tr \left( \left( W B^{\mathrm{Cov} \star}_{r} W + \varepsilon a I_d \right)^{1/2} \right).
\]
Let $\lambda_{d}\ge\ldots\ge\lambda_{1} = 0$ be the eigenvalues of $W B^{\mathrm{Cov}\star}_{r} W$. Since adding $\varepsilon aI_d$ shifts every eigenvalue by $\varepsilon a$,
\begin{align*}
&\Tr \left[
\left( W B^{\mathrm{Cov} \star}_{r} W +
\varepsilon a I_d
\right)^{1/2} -
\left( W B^{\mathrm{Cov} \star}_{r} W \right)^{1/2} \right] \\
&=
\sum_{i=1}^{d} \left( \sqrt{\lambda_i+\varepsilon a}
- \sqrt{\lambda_i} \right) \geq \sqrt{\lambda_{1}+\varepsilon a} - \sqrt{\lambda_{1}} =
\sqrt{\varepsilon a}.
\end{align*}
Combining the above, we get
\[
D^2_{\mathrm{ABW}}\bigl(\Sigma^\mu,\Sigma(B^{\mathrm{Cov}}_{\varepsilon,r})\bigr)
-
D^2_{\mathrm{ABW}}\bigl(\Sigma^\mu,\Sigma(B^{\mathrm{Cov}\star}_{0:T})\bigr)
\le
\varepsilon \Tr(Q_r) - 2 \sqrt{\varepsilon a},
\]
where the right-hand side is strictly negative for all sufficiently small $\varepsilon>0$.

We now show that, for all $\varepsilon>0$, $B^{\mathrm{Cov}}_{\varepsilon,r}$ strictly increases $\mathrm{(D_r)}$; contradicting the maximality of $B^{\mathrm{Cov}\star}_{0:T}$. To this end, define $J(B^\mathrm{Cov}_{0:T}) := \sum_{t=0}^T J_t(B^\mathrm{Cov}_{0:T})$ by
\[
J_t(B^\mathrm{Cov}_{0:T})
:=
\Tr\Bigl(
\Sigma_{X_t,X_t}(B^\mathrm{Cov}_{0:T})
-
\Sigma_{X_t,Y_{0:t}}(B^\mathrm{Cov}_{0:T})
\Sigma^\dagger_{Y_{0:t},Y_{0:t}}(B^\mathrm{Cov}_{0:T})
\Sigma_{Y_{0:t},X_t}(B^\mathrm{Cov}_{0:T})
\Bigr).
\]
Note that $J(B^\mathrm{Cov}_{0:T})$ equals the inner infimum of $\mathrm{(D_r)}$; see also Remark~\ref{covariance}. First, by \eqref{Eqn:SigmaXY},
\begin{align*}
\Sigma_{(X_t,Y_{0:t}),(X_t,Y_{0:t})}(B^{\mathrm{Cov}}_{\varepsilon,r}) &=
\Sigma_{(X_t,Y_{0:t}),(X_t,Y_{0:t})}(B^{\mathrm{Cov}\star}_{0:T})\\
&+
\varepsilon
\begin{pmatrix}
(M_X)_{t,0:T}\\
(M_Y)_{0:t,0:T}
\end{pmatrix}
U
\mathrm{diag}(E^r)
U^\top
\begin{pmatrix}
(M_X)_{t,0:T}\\
(M_Y)_{0:t,0:T}
\end{pmatrix}^{\top}.
\end{align*}
Combining this with the representation in Lemma~\ref{HelpfulRewrite}, for all $t \in \T$,
\begin{align}
J_t(B^{\mathrm{Cov}}_{\varepsilon,r})
&=
\inf_{K \in \R^{n \times m(t+1)}}
\Bigg\{
\Tr\left(
[I_n,-K]
\Sigma_{(X_t,Y_{0:t}),(X_t,Y_{0:t})}(B^{\mathrm{Cov} \star}_{0:T})
[I_n,-K]^\top
\right) \nonumber\\
& + 
\varepsilon
\left\|
\bigl(
(M_X)_{t,r:T}-
K (M_Y)_{0:t,r:T}
\bigr)
U_{r:T,r}
\right\|_F^2
\Bigg\} \ge  J_t(B^{\mathrm{Cov} \star}_{0:T}),\label{JtDecomposition}
\end{align}
which follows by lower-bounding the infimum by the sum of the two associated infima, using that the second infimum is nonnegative, and recognizing that, again by Lemma~\ref{HelpfulRewrite}, the first infimum equals $J_t(B^{\mathrm{Cov} \star}_{0:T})$.

For $t=r$, however, we get an even better bound on the second infimum. Considering \eqref{EntryMxMy}, $(M_X)_{r,r:T}U_{r:T,r}$ vanishes everywhere except in the $(r,r)$-entry, being equal to $(0_{n \times m}, I_n)$. Moreover, $(M_Y)_{0:r,r:T}U_{r:T,r}$ is nonzero only on the $(r,r)$-block, which equals $(I_m, C_r)$. Hence, for all $K=(K_0,\ldots,K_r) \in \R^{n \times m(r+1)}$,
\begin{equation}\label{Eqn:RewriteTime.r}
\| \bigl( (M_X)_{r,r:T}- K (M_Y)_{0:r,r:T} \bigr) U_{r:T,r} \|_F^2
=
\|(0, I_n)-{K_r}(I_m, C_r)\|_{\mathrm F}^2
=
\|K_r\|_{\mathrm F}^2
+
\|I_n-K_r C_r\|_{\mathrm F}^2.
\end{equation}
To bound this term independently of $K$, we use the bound $\|{K_r}C_r\|_F \le \sigma_{\max}(C_r) \|{K_r}\|_F$ to infer
\begin{align*}
\|I_n\|_{\mathrm F}
&\le
\|I_n-K_r C_r\|_{\mathrm F} + \| K_r C_r\|_{\mathrm F}
\le
\|I_n-K_r C_r\|_{\mathrm F} + \sigma_{\max}(C_r) \| K_r \|_{\mathrm F}\\
&\le
\bigl(1+\sigma_{\max}(C_r)\bigr)\bigl(\|I_n-K_r C_r\|_{\mathrm F} + \| K_r \|_{\mathrm F}\bigr).
\end{align*}
This implies
\[
\|I_n - K_r C_r\|_{\mathrm F} + \| K_r \|_{\mathrm F}
\ge
\|I_n\|_{\mathrm F} / \bigl(1+\sigma_{\max}(C_r)\bigr) >0,
\]
for all $K$. Plugging this lower bound and \eqref{Eqn:RewriteTime.r} in \eqref{JtDecomposition}, we conclude that $J_r(B^{\mathrm{Cov}}_{\varepsilon,r}) > J_r(B^{\mathrm{Cov} \star}_{0:T})$, and hence
\[
J(B^{\mathrm{Cov}}_{\varepsilon,r}) =
\sum_{t=0}^T J_t(B^{\mathrm{Cov}}_{\varepsilon,r}) >
\sum_{t=0}^T J_t(B^{\mathrm{Cov} \star}_{0:T}) =
J(B^{\mathrm{Cov} \star}_{0:T}).
\]
However, this contradicts the maximality of $B^{\mathrm{Cov} \star}_{0:T}$, proving that $\Sigma (B^{\mathrm{Cov} \star}_{0:T}) \succ 0$ necessarily.

Notably, the above argument also shows $J(B^{\mathrm{Cov}}_{0:T} + \varepsilon E^j) > J(B^{\mathrm{Cov}}_{0:T})$ for any $B^{\mathrm{Cov}}_{0:T} \in (\mathbb{S}_+^d)^\tau$, $j \in \T$, and $\varepsilon>0$. By a similar argument, $B^{\mathrm{Cov}\star}_{0:T}$ necessarily satisfies $D_{ABW}(\Sigma^\mu,\Sigma(B^{\mathrm{Cov}\star}_{0:T}))=\rho$, as otherwise, for any $j \in \T$, $(B^{\mathrm{Cov}\star}_{0:T}+ \varepsilon E^j)$ is by continuity still feasible for a sufficiently small $\varepsilon>0$ while strictly increasing $J$.

The latter boundary argument further implies uniqueness of $\Sigma^\star$. Assume, toward a contradiction, that there are two distinct maximizers $\Sigma_1^\star, \Sigma_2^\star$. Since $\Sigma^\mu\succ0$ implies strict convexity of $\Sigma \mapsto D^2_{ABW}(\Sigma^\mu,\Sigma)$, as can be verified using its decomposition in Theorem~\ref{GelbrichBoundACMStructure}, the choice $\Sigma_\lambda=\lambda \Sigma_1^\star + (1-\lambda) \Sigma_2^\star\in \cA_\rho$ with $\lambda\in(0,1)$ would satisfy $D_{ABW}(\Sigma^\mu,\Sigma_\lambda)<\rho$. But by concavity of $\Sigma \mapsto \min_{\psi \in \cT_c^\ell} \cR(\psi,\Sigma)$, such $\Sigma_\lambda$ would be optimal as well, which gives the desired contradiction.

Let us now tackle uniqueness of $\psi^\star$. Write $v$ for the optimal value of both $\mathrm{(P)}$ and $\mathrm{(D)}$. Let $\psi^\star \in \cT_c$ be a minimizer of $\mathrm{(P)}$, and let $\Sigma^\star \succ 0$ be the maximizer of $\mathrm{(D_r)}$. Then,
\begin{align*}
\E_\nu [\|\psi^\star(Y)-X\|_2^2]
&\le
\sup_{\nu \in \cU_\rho(\mu)} \E_\nu [\|\psi^\star(Y)-X\|_2^2]
= v = \inf_{\psi \in \cT^{\ell}_c} \cR(\psi,\Sigma^\star)
\\
& =
\inf_{\psi \in \cT_c} \E_{\nu^{\Sigma^\star}} [\|\psi(Y)-X\|_2^2] \le
\E_{\nu^{\Sigma^\star}} [\|\psi^\star(Y)-X\|_2^2]
\end{align*}
holds for all $\nu \in \cU_\rho(\mu)$, since for $\nu^{\Sigma^\star}$ the infimum over $\mathcal{T}_c$ is assumed by an affine estimator. Plugging in $\nu = \nu^{\Sigma^\star}$ shows that $\psi^\star=(\psi^\star_t)_{t \in \T}$ is the unique minimizer of $\mathrm{(P)}$, as it is necessarily given by $\psi^\star_t = {\E_{\nu^{\Sigma^\star}}[X_t \mid Y_{0:t}]}$. This uses $\Sigma^\star \succ 0$, which ensures the law of $Y_{0:t}$ under $\nu^{\Sigma^\star}$ to be equivalent to Lebesgue measure on $\R^{m(t+1)}$.
\end{proof}

\subsection{SDP reformulation}
We now rewrite problem $\mathrm{(D_r)}$ as a semidefinite program. For brevity, we write $\Sigma := \Sigma \bigl(B^\mathrm{Cov}_{0:T}\bigr)$, which by Lemma~\ref{SufficientACMS} linearly depends on $B^\mathrm{Cov}_{0:T}$.

\begin{problem}[SDP reformulation]\label{SDPproblem}
Consider the semidefinite program
\begin{align*}
\max_{\substack{ B_{0:T}^{\operatorname{Cov}}\succeq0,\,S_{0:T}\succeq0\\
Z_{0:T}\in (\R^{d \times d})^{\tau}
}}
\quad
& \sum_{t=0}^T \Tr(S_t)
\\[-0.7em]
\tag{SDP} \text{such that}
\quad
&
\begin{pmatrix}
\Sigma_{Y_{0:t},Y_{0:t}}
&
\Sigma_{Y_{0:t},X_t}
\\
\Sigma_{X_t,Y_{0:t}}
&
\Sigma_{X_t,X_t}-S_t
\end{pmatrix}
\succeq 0, \;
\begin{pmatrix}
R_{t}^\top A_t^{\operatorname{Cov}}R_{t}
&
Z_{t}
\\
Z_{t}^\top
&
B_t^{\operatorname{Cov}}
\end{pmatrix}
\succeq 0,
\; \forall t \in \mathbb{T}.
\\[0.0em]
&
\sum_{s=0}^{T}
\left[
\Tr\!\left(P_{s}A_s^{\operatorname{Cov}}\right)
+
\Tr\!\left(Q_{s}B_s^{\operatorname{Cov}}\right) - 2\Tr(Z_{s}) \right]
\leq \rho^2.
\end{align*}
\end{problem}

\begin{theorem}[SDP reformulation characterization]\label{SDPcharacterization}
There is a one-to-one correspondence between families $B_{0:T}^{\operatorname{Cov}\star}$ arising from optimal solutions $\left(B_{0:T}^{\operatorname{Cov}\star}, S_{0:T}^\star, Z_{0:T}^\star\right)$ to $\mathrm{(SDP)}$ and maximizers $\Sigma^\star = \Sigma \left(B_{0:T}^{\operatorname{Cov}\star}\right)$ to the outer maximum in $\mathrm{(D_r)}$. Moreover, $\mathrm{(D_r)}$ and $\mathrm{(SDP)}$ share the same optimal value.
\end{theorem}

Note that Theorem~\ref{SDPcharacterization} combined with the existence result Theorem~\ref{SectionSPExistence} and the uniqueness result Theorem~\ref{UniqueThm} implies that $\mathrm{(SDP)}$ admits an optimal solution with uniquely determined family $B_{0:T}^{\operatorname{Cov}\star}$.

\begin{proof}[Proof of Theorem~\ref{SDPcharacterization}]
By virtue of \eqref{Eqn:RewriteDrGaussianConditional}, it holds that
\[
\mathrm{(D_r)}=\max_{\Sigma \in \cA_\rho} \; \sum_{t=0}^{T} \Tr({\Sigma}_{X_t, X_t} - {\Sigma}_{X_t, Y_{0:t}}
{\Sigma}_{Y_{0:t}, Y_{0:t}}^\dagger {\Sigma}_{Y_{0:t}, X_t}).
\]
By Lemma~\ref{GeneralSchurComplement}, for a matrix $S_t \succeq 0$, the condition
\[
\begin{pmatrix}
\Sigma_{Y_{0:t},Y_{0:t}} & \Sigma_{Y_{0:t},X_t}\\
\Sigma_{X_t,Y_{0:t}} & \Sigma_{X_t,X_t}-S_t
\end{pmatrix}
\succeq 0
\]
is equivalent to $\Sigma_{X_t,X_t}- \Sigma_{X_t,Y_{0:t}} \Sigma^\dagger_{Y_{0:t},Y_{0:t}} \Sigma_{Y_{0:t},X_t} \succeq S_t$. This allows to rewrite
\[
\sum_{t=0}^T
\Tr( \Sigma_{X_t,X_t} - \Sigma_{X_t,Y_{0:t}}
\Sigma_{Y_{0:t},Y_{0:t}}^\dagger
\Sigma_{Y_{0:t},X_t})
=
\max_{S_{0:T} \succeq 0} \left\{
\sum_{t=0}^T \Tr(S_t) \mid
\begin{pmatrix}
\Sigma_{Y_{0:t},Y_{0:t}}
&
\Sigma_{Y_{0:t},X_t}
\\
\Sigma_{X_t,Y_{0:t}}
&
\Sigma_{X_t,X_t}-S_t
\end{pmatrix}
\succeq 0 \right\},
\]
where the maximum is attained by $S_{0:T}$ with $S_t = \Sigma_{X_t,X_t} - \Sigma_{X_t,Y_{0:t}} \Sigma_{Y_{0:t},Y_{0:t}}^\dagger \Sigma_{Y_{0:t},X_t} \succeq 0$ for $t \in \T$. Moreover, applying Lemma~\ref{ConvolutedTraceTermRewrite} to each summand in the decomposition of $D^2_{\mathrm{ABW}}$ from Theorem~\ref{GelbrichBoundACMStructure}, the constraint $D^2_{\mathrm{ABW}}\bigl(\Sigma^\mu,\Sigma(B^{\mathrm{Cov}}_{0:T})\bigr) \le \rho^2$ is equivalent to
\[
\exists \, Z_{0:T} \text{ with }
\begin{pmatrix}
R_{t}^\top A_t^{\operatorname{Cov}} R_{t} & Z_{t}\\
Z_{t}^\top & B_t^{\operatorname{Cov}}
\end{pmatrix}
\succeq 0,
\quad
\sum_{s=0}^{T} \bigl(
\Tr\left(P_{s}A_s^{\operatorname{Cov}}\right)
+
\Tr\left(Q_{s}B_s^{\operatorname{Cov}}\right) - 2\Tr(Z_{s})
\bigr)
\leq \rho^2.
\]
Altogether, this yields the result.
\end{proof}

We next discuss a computationally efficient implementation of $\mathrm{(SDP)}$. Our terminology and complexity analysis are based on Chapter 5.3 in \cite{Nesterov2018}. For brevity, we simultaneously store the independent entries determining $B^\mathrm{Cov}_{0:T}$, $S_{0:T}$, $Z_{0:T}$ in one vector $x \in \R^N$. Further, for all $t \in \T$ we define
\[
\Sigma_t:=
\begin{pmatrix}
\Sigma_{Y_{0:t},Y_{0:t}} & \Sigma_{Y_{0:t},X_t}\\
\Sigma_{X_t,Y_{0:t}} & \Sigma_{X_t,X_t}-S_t
\end{pmatrix},
\qquad
B^{AW}_t:=
\begin{pmatrix}
R_{t}^\top A_t^{\operatorname{Cov}}R_{t}
&
Z_{t}
\\
Z_{t}^\top
&
B_t^{\operatorname{Cov}}
\end{pmatrix},
\]
\[
b_{AW}:=\rho^2 - \sum_{s=0}^{T} \left[ \Tr\!\left(P_{s}A_s^{\operatorname{Cov}}\right) + \Tr\!\left(Q_{s}B_s^{\operatorname{Cov}}\right) - 2\Tr(Z_{s}) \right].
\]
Although $B^{AW}_t$, $b_{AW}$, and $\Sigma_t$ are functions of $x$, we omit this dependence in the notation. To further simplify notation, we often denote $B_{t}:=B^\mathrm{Cov}_{t}$. The Schur complement of $\Sigma_{Y_{0:t},Y_{0:t}}$ in $\Sigma_t$ is given by $E_t:=\Sigma_{X_t,X_t}-S_t-\Sigma_{X_t,Y_{0:t}}\Sigma_{Y_{0:t},Y_{0:t}}^{-1}\Sigma_{Y_{0:t},X_t}$. We then introduce the barrier function
\[
\Phi(x):=
-\log\det \Sigma_{Y_{0:T},Y_{0:T}}
-\sum_{t=0}^{T}\log\det E_t
-\sum_{t=0}^{T}\log\det S_t
-\sum_{t=0}^{T}\log\det B^{AW}_t
-\log b_{AW},
\]
which is a \textit{$\vartheta$-self-concordant barrier} with $\vartheta=\tau(3m+4n)+1$ for the feasibility set in $\mathrm{(SDP)}$, as defined in Definition~\ref{Def:SelfConcordantBarrier} and proven in Lemma~\ref{Lem:PhiBarrier}.

\begin{remark}
A more conventional barrier function would be to replace the $-\log\det \Sigma_{Y_{0:T},Y_{0:T}} -\sum_{t=0}^{T}\log\det E_t$ term in $\Phi(x)$ by $-\sum_{t=0}^{T}\log\det \Sigma_t$. However, this choice would yield a barrier parameter $\vartheta=O(\tau^2)$, while our barrier achieves $\vartheta=O(\tau)$. This improved dependence on $\tau$ will be useful in the later complexity analysis.
\end{remark}

\medskip
We now introduce a path-following algorithm for solving $\mathrm{(SDP)}$, building upon Algorithm~5.3.29 of \cite{Nesterov2018}.\footnote{In the notation of \cite{Nesterov2018}, we use his algorithms for $\tau=1/4$, $\beta=1/9$, $\gamma=5/36$.}

\begin{remark}[A word on the initialization]\label{InitialPointSDP}
The only undefined part in the following algorithm is the initialization point $x^{(0)}$. This initial point needs to be strictly feasible, i.e., be in the interior of the feasibility set in (SDP). In that sense, one feasible choice, writing $\delta := \rho^2 / \bigl( 2 \sum_{t=0}^{T} \Tr(R_t) \bigr)$, is $x^{(0)}$ given by $Z_t=R_t A^\mathrm{Cov}_t$ and the independent entries of $B_t = A^{\mathrm{Cov}}_t + \delta I_d$ and $S_t = \frac12\bigl( \Sigma_{X_t,X_t} -(\Sigma_{X_{0:T},Y_{0:T}}L^{-\top})_{t,0:t}(\Sigma_{X_{0:T},Y_{0:T}}L^{-\top})_{t,0:t}^\top \bigr)$, where $\Sigma=\Sigma(B_{0:T})$.
\end{remark}

\begin{remark}
As defined by \cite[p. 337, 344]{Nesterov2018}, for an interior feasible point $x$, $\Phi$ induces the \textit{local norm}
\[
\|h\|_x:=\sqrt{h^\top\nabla^2\Phi(x)h}, \quad h \in \R^N,
\]
which measures their size weighted by how rapidly the barrier slope changes in that direction. Further, $\Phi$ induces the \emph{dual local norm}
\[
\|g\|_x^*
:=\sqrt{g^\top[\nabla^2\Phi(x)]^{-1}g}, \quad g \in \R^N.
\]
The latter measures the maximal value that the linear functional $g^\top h$ has in directions $h \in \R^N$ with local norm $\|h\|_x\leq1$, as \cite[p. 378]{Nesterov2018} shows that $\|g\|_x^* =\sup_{\|h\|_x\leq1}|g^\top h|$.
\end{remark}
Note that the entries of the vector $c:=\nabla_x \bigl(-\sum_{t=0}^T \Tr (S_t) \bigr)$ equal
\begin{equation}\label{GradientSDPObjective}
c_i=
\begin{cases}
-1, & \text{if } x_i \text{ is a diagonal entry of } S_t,\\
0, & \text{else}.
\end{cases}
\end{equation}

\begin{algorithm}[t!]
\caption*{\textbf{Algorithm~A-SDP}: Interior-point path-following implementation of $\mathrm{(SDP)}$}
\begin{algorithmic}[1]
\Function{Compute-Derivatives}{$x$} \label{line:FunctionStart}
\State Compute the covariance matrix $\Sigma_{(X;Y),(X;Y)}$ in \eqref{Eqn:SigmaXY}. \label{line:GeneralSigma}
\State Factor $\Sigma_{Y_{0:T},Y_{0:T}}=LL^\top$ (Cholesky); reuse $L$ to compute all $\Sigma_{Y_{0:t},Y_{0:t}}$.
\State Compute $L^{-1}M_YU$ and $\Sigma_{X_{0:T},Y_{0:T}}L^{-\top}$ by triangular solves and store both. \label{line:Stored2Factors}
\State Initialize the sum \eqref{Eqn:DecomposeInTime} as $0$ and $b_{AW} \gets \rho^2 - \sum_{s=0}^T \Tr (P_s A^\mathrm{Cov}_s)$.
\For{$t=0,\ldots,T$}
\State Compute and add the time-$t$ term to the sum \eqref{Eqn:DecomposeInTime}, using line~\ref*{line:Stored2Factors}.
\State Compute $E_t=\Sigma_{X_t,X_t}-S_t - ( \Sigma_{X_{0:T},Y_{0:T}}L^{-\top} )_{t,0:t} ( \Sigma_{X_{0:T},Y_{0:T}}L^{-\top} )_{t,0:t}^{\top}$, with lines~\ref*{line:GeneralSigma}, \ref*{line:Stored2Factors}.
\State Assemble $\Sigma_t$, $B_t^{AW}$, and set $b_{AW} \gets b_{AW} - \Tr(Q_t B^\mathrm{Cov}_t) + 2 \Tr(Z_t)$.
\State Factor $E_t$, $S_t$, and $B_t^{AW}$. \label{line:FactorizeESB}
\State Use \eqref{Eqn:InnerProductDecomposeSigmat} and \eqref{Eqn:InnerProductDecomposeSigmaY0t} to compute and store the scalar products $u^\top\Sigma_t^{-1}v$ needed for computing the partial derivatives in \eqref{Eqn:1stDerivative} and \eqref{Eqn:2ndDerivative} \label{line:products}.
\EndFor
\State Compute $\nabla\Phi(x)$ using \eqref{Eqn:1stDerivative}, the rewrite \eqref{Eqn:LowRankAccess}, and line~\ref*{line:products} for traces involving $\Sigma^{-1}_t$.
\State Compute $\nabla^2\Phi(x)$ using \eqref{Eqn:2ndDerivative}, the values stored in line~\ref*{line:products}, and the rewrite \eqref{Eqn:LowRankAccess} for terms involving $\Sigma_t^{-1}$. The sum \eqref{Eqn:DecomposeInTime} is used for the traces involving $\Sigma^{-1}_{Y_{0:t},Y_{0:t}}$. The remaining terms are computed using $b_{AW}$ and the factorizations of $S_t$, $B^{AW}_t$.
\State \Return $\nabla\Phi(x),\nabla^2\Phi(x)$
\EndFunction \label{line:FunctionEnd}
\Statex \textbf{Phase 1: Initialization.} Pick a strictly feasible $x^{(0)}$; e.g. the one in Remark~\ref{InitialPointSDP}.
\State Compute and store $\nabla \Phi(x^{(0)})$, $\nabla^2 \Phi(x^{(0)})$.
\Statex \textbf{If $\bigl\|\nabla \Phi(x^{(0)})\bigr\|^*_{x^{(0)}}>1/9$ do Phase 2: Centering}, given by Algorithm~5.3.33 in \cite{Nesterov2018}. Assign its output to $x$.
\State $s \gets 0$
\Statex \textbf{Phase 3: Path-following}
\State Compute $c=\nabla_x \bigl(-\sum_{t=0}^T \Tr (S_t) \bigr)$, as in Remark~\ref{GradientSDPObjective}.
\While{$s\varepsilon<\vartheta+{\sqrt{\vartheta}}/8+{1}/{72}$}
\State Compute $\nabla \Phi(x)$ and $\nabla^2 \Phi(x)$ using \Call{Compute-Derivatives}{$x$}.
\State Solve for $v$ in $\nabla^2\Phi(x)v=c$.
\State $s\gets s+ {5}/({36\sqrt{c^\top v}})$
\State Compute $\Delta x$ by solving $\nabla^2\Phi(x) \Delta x =\nabla\Phi(x)+s c$.
\State With $\lambda \gets \|\Delta x\|_x$, set damping parameter $\alpha \gets {(1+\lambda)}/{(1+\lambda+\lambda^2)}$.
\State $x \gets x - \alpha\Delta x$
\EndWhile
\State \Return $(B_t,S_t,Z_t)_{t=0}^T$ represented by $x$
\end{algorithmic}
\end{algorithm}

\begin{remark}[A second word on the initialization]
In order to have Nesterov's iteration complexity guarantee for the path-following method requires an initial point $x^{(0)}$ sufficiently close to the \emph{analytic center} of $\mathrm{dom}\Phi$, defined as $x_{\Phi}^* := \arg\min_{x \in \operatorname{dom}\Phi} \Phi(x)$ with $\operatorname{dom}\Phi:=\{x:\Phi(x)<+\infty\}$. More precisely, $x^{(0)}$ must satisfy
\begin{equation}\label{Eqn:AnalyticCenterNewtonDecrement}
\bigl\| \nabla \Phi(x^{(0)}) \bigr\|^*_{x^{(0)}}
\le
1/9.
\end{equation}
Otherwise, Phase 2 of Algorithm~A-SDP first implements Nesterov's auxiliary centering Algorithm~5.3.33 to obtain such a point. This method needs no more than $O\bigl(\sqrt{\tau} \log(2+\tau \|\nabla \Phi(x^{(0)})\|^*_{x^*_\Phi})\bigr)$ iterations, yielding a total complexity of $O\bigl(\tau^{3.5} \log \bigl( 2+ \tau \|\nabla \Phi(x^{(0)})\|^*_{x^*_\Phi}\bigr)\bigr)$ arithmetic operations; see \cite[p. 384]{Nesterov2018}.
\end{remark}

\begin{theorem}[Computational complexity of A-SDP]\label{ThmComplexity}
Assume the initial point $x^{(0)}$ satisfies condition \eqref{Eqn:AnalyticCenterNewtonDecrement}. Then, for fixed $m$,$n$, $\varepsilon > 0$, and $c$ as in Remark~\ref{GradientSDPObjective}, Algorithm~A-SDP computes an $\varepsilon$-optimal solution\footnote{By definition, the objective value of an $\varepsilon$-optimal solution differs from the optimal value by at most $\varepsilon$.} in $O\bigl(\tau^{3.5}\log\bigl({2+\tau\|c\|^*_{x_\Phi^*}}/{\varepsilon}\bigr)\bigr)$ arithmetic operations.
\end{theorem}

The proof of Theorem~\ref{ThmComplexity} is given in Appendix~\ref{SectionProofThmComplexity}. Note that the problem-specific $\|c\|^*_{x_\Phi^*}$ may itself depend on $\tau$. If this dependence is at most polynomial in $\tau$, i.e. $\|c\|^*_{x_\Phi^*}=O(\tau^p)$ for some $p>0$, then for fixed $\varepsilon >0$, the computational complexity is hence $O(\tau^{3.5}\log(\tau))$.
\subsection{Computational examples}
Both computational examples we now present can be reproduced using the source code at \url{github.com/e-koll/DRKF-AdaptedWasserstein} on GitHub. They were performed on a Macbook Pro with an M5 Pro chip and 24 GB of RAM.
\subsubsection*{Example 1: Classical versus adapted Wasserstein robustness}
We illustrate how classical and adapted Wasserstein ambiguity lead to different robust filters by considering a two-period scalar example. Consider $\T=\{0,1\}$ with $A_1=0$, $C_0=0$, and $C_1=1$. The state-measurement equations then take the form
\begin{align*}
\left\{
\begin{aligned}
X_0 &= W_0, &\quad Y_0&=V_0,\\
X_1 &= W_1, &\quad Y_1&=X_1+V_1.
\end{aligned}
\right.
\end{align*}
Let $N_1,\ldots,N_4 \sim \mathcal{N}(0,1)$ be independent. We choose the nominal law $\mu$ by $W_0=N_3$, $W_1=N_4$, $V_0=0.25 N_1$, and $V_1=2N_1 + 0.25 N_2$. As an alternative, consider $\nu$ given by $\widetilde W_0=N_3$, $\widetilde W_1=N_4$, $\widetilde V_0=0.03125 N_1$, and $\widetilde V_1=0.25 N_1+2N_2$. Then, both $\mu$ and $\nu$ satisfy (ACMS) with the same conditional mean structure
\[
a_0=0, \quad a_1=0, \quad A^M_1=\mathrm{diag}(8,0).
\]
However, the laws differ significantly in how strongly past observations reveal future measurement noise, since
\begin{align*}
Y_1-8Y_0 &= X_1+0.25N_2 \quad\quad \text{under }\mu,\\
\widetilde Y_1-8\widetilde Y_0 &= \widetilde X_1+2N_2 \quad\qquad\ \text{under }\nu.
\end{align*}
This reveals a lot of information structure in the nominal law $\mu$, which should not simply be disregarded, and is accounted for in the adapted Wasserstein-$2$ distance. Using Proposition \ref{W2onGaussian} and Theorem \ref{GelbrichBoundACMStructure}, it is easy to compute\footnote{All numerical values from computations reported in this subsection have been rounded to two decimal places.}
\[
\W_2(\mu,\nu) \approx 0.24, \qquad \AW_2(\mu,\nu) \approx 2.48.
\]
Thus, while the two joint laws are close in classical Wasserstein distance, the adapted Wasserstein distance recognizes the difference in their information structure.

We now compare the robust estimators for $\W_2$ and $\AW_2$ ambiguity sets with radius $\rho=1$, both restricted to laws satisfying (ACMS) with the nominal conditional mean structure. Using Algorithm~A-SDP, we compute that the robust estimator in the $\AW_2$ case is given by
\[
\psi^{\star}_{0,\AW_2}(Y_0)=0, \qquad \psi^{\star}_{1,\AW_2}(Y_0,Y_1)\approx0.9(Y_1 - 8 Y_0).
\]
In comparison the robust estimator in the $\W_2$ case, whose computation may be carried out in a similar fashion, is
\[
\psi^{\star}_{0,\W_2}(Y_0)=0, \qquad \psi^{\star}_{1,\W_2}(Y_0,Y_1)\approx0.25(Y_1 - 8 Y_0).
\]
Thus, the $\W_2$-robust estimator is considerably more conservative than its $\AW_2$ counterpart, as it must also account for alternative laws with substantially different, potentially implausible temporal information structures.

\subsubsection*{Example 2: Tracking problem}
The code implementing the tracking problem uses an error tolerance $\varepsilon=0.2$ and an ambiguity radius of $\rho=0.2\sqrt{\tau}$, for varying numbers of time steps $\tau=T+1$. In this example, we choose $n=2$ and $m=1$, with the state $X_t=(X^1_t,X^2_t)^\top$ consisting of the position $X^1_t$ and velocity $X^2_t$ at time $t$, and $Y_t$ providing a noise measurement of the position $X^1_t$ at time $t$. Under the nominal model, we pick the measurement noise process $V_t$ to be $\mathrm{AR}(1)$, satisfying $V_t = \alpha V_{t-1} + \gamma_t$ with $\gamma_t\stackrel{i.i.d.}{\sim} \cN(0,1)$, $\alpha=0.95$ for all $t \ge 1$, and $V_0 \sim \cN(0,1)$. Independently, the state noise process satisfies $W_t=(W^1_t,W^2_t)^\top\stackrel{i.i.d.}{\sim} \cN(0,I_2)$. Further, we choose $A_t = \begin{pmatrix} 1 & 1 \\ 0 & 1 \end{pmatrix}$ and $C_t = \begin{pmatrix} 1 & 0 \end{pmatrix}$. The state-measurement equations then take the form
\begin{align*}
\left\{
\begin{aligned}
X^1_t &= X^1_{t-1} + X^2_{t-1} + W^1_t, && t\in \T\setminus\{0\},\qquad X^1_0=W^1_0,\\
X^2_t &= X^2_{t-1} + W^2_t, && t\in \T\setminus\{0\},\qquad X^2_0=W^2_0,\\
Y_t &= X^1_t + V_t, && t\in \T.
\end{aligned}
\right.
\end{align*}
Given below is a table recording the optimal cumulative mean squared error (MSE), given by the objective value $\sum_{t=0}^{T}\Tr(S_t^\star)$ of (SDP), and the runtime in seconds for different horizons $\tau$. The accompanying figures show the average MSE per time step, $\tau^{-1}\sum_{t=0}^{T}\operatorname{Tr}(S_t^\star)$, as a function of $\tau$, and the runtime on a log-log scale, together with a reference line of slope $3.5$, corresponding to the $\tau^{3.5}$ factor in the complexity bound. All results were generated by the code provided on GitHub.

\begin{table}[H]
    \centering
    \begin{tabular}{
        rcc@{\hspace{0.2cm}\vrule\hspace{0.2cm}}
        rcc@{\hspace{0.2cm}\vrule\hspace{0.2cm}}
        rcc
    }
        \toprule
        $\tau$ & Objective & Runtime $(s)$ &
        $\tau$ & Objective & Runtime $(s)$ &
        $\tau$ & Objective & Runtime $(s)$ \\
        \midrule
         10 &   66.0089 &    0.71 &  70 &  856.1595 &  277.42 & 130 & 1684.6387 & 2384.86 \\
         20 &  179.3022 &    4.28 &  80 &  994.2051 &  441.85 & 140 & 1822.7286 & 3577.91 \\
         30 &  308.5762 &   14.95 &  90 & 1132.2812 &  667.68 & 150 & 1960.8178 & 4593.19 \\
         40 &  443.5286 &   35.84 & 100 & 1270.3685 &  934.18 & 160 & 2098.9071 & 5720.58 \\
         50 &  580.5055 &   74.58 & 110 & 1408.4580 & 1299.33 & 170 & 2236.9961 & 7249.78 \\
         60 &  718.2049 &  163.51 & 120 & 1546.5482 & 1850.63 & 180 & 2375.0847 & 8885.84 \\
        \bottomrule
    \end{tabular}
    \caption{Optimal cumulative MSE and runtime of the tracking problem with varying $\tau$.}
    \label{tab:computational_results}
\end{table}
\vspace{-0.75em}
\begin{figure}[H]
    \centering
    \begin{minipage}[t]{0.47\textwidth}
        \centering
        \includegraphics[width=\linewidth]{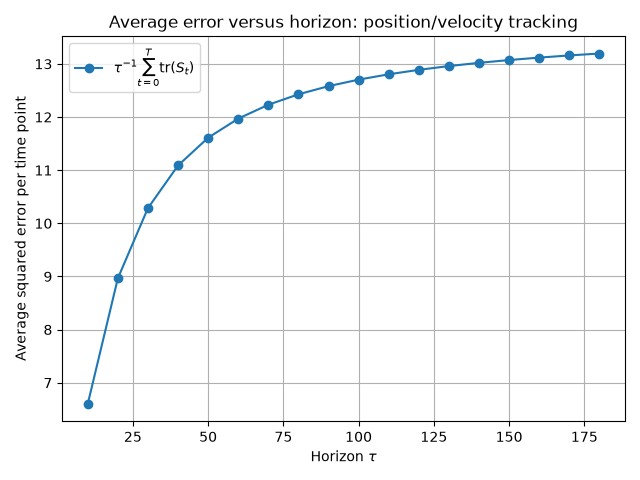}
        \caption*{(a) Average MSE per time step versus $\tau$}
    \end{minipage}
    \hfill
    \begin{minipage}[t]{0.47\textwidth}
        \centering
        \includegraphics[width=\linewidth]{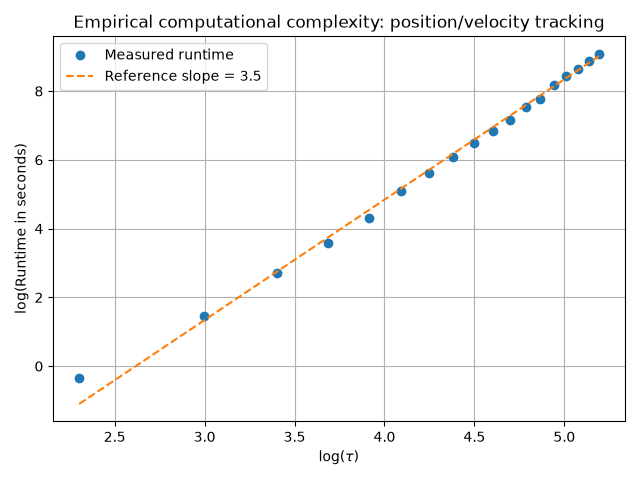}
        \caption*{(b) Runtime scaling with $\tau$ (log-log scale)}
    \end{minipage}
    \caption{Average MSE per time step and runtime scaling of the tracking problem with $\tau$.}
    \label{fig:tracking_empirical}
\end{figure}

\appendix
\renewcommand{\theHlemma}{appendix.\arabic{lemma}}

\section{Appendix}
\subsection{Auxiliary results}
To establish the existence of a saddle point in our distributionally robust filtering problem, we use the following result, adapted from \cite[p. 518]{Bertsekas2015}.
\begin{proposition}[Saddle point theorem]\label{Saddle-Point-Theorem}
Let $\mathcal A \subseteq \R^N$ and $\mathcal B \subseteq \R^M$ be nonempty, closed and convex. Let $f : \mathcal A \times \mathcal B \to \R$ be continuous in each variable, convex in the first and concave in the second. Assume further that $\mathcal B$ is compact, and that $\{x \in \mathcal A : f(x,\bar z) \leq \bar\gamma\}$ is nonempty and compact for some $\bar z \in \mathcal B$, $\bar\gamma \in \R$. Then $f$ has a saddle point.
\end{proposition}
We use the generalized Schur complement to reformulate matrix inequalities involving pseudoinverses as semidefinite constraints to derive the semidefinite programming reformulation of our filtering problem. We reproduce the result below from \cite{GallierSchur2019}.
\begin{lemma}[Generalized Schur Complement]\label{GeneralSchurComplement}
Given $S \in \mathbb{S}^{n+m}$,
\[
\begin{pmatrix}
S_{xx} & S_{xy}\\
S_{yx} & S_{yy}
\end{pmatrix}
= S \succeq 0
\iff
\left\{
\begin{aligned}
S_{xx} &\succeq 0,\\
(I_n-S_{xx}S_{xx}^\dagger)S_{xy} &= 0,\\
S_{yy}-S_{yx}S_{xx}^\dagger S_{xy} &\succeq 0,
\end{aligned}
\right.
\iff
\left\{
\begin{aligned}
S_{yy} &\succeq 0,\\
(I_m-S_{yy}S_{yy}^\dagger)S_{yx} &= 0,\\
S_{xx}-S_{xy}S_{yy}^\dagger S_{yx} &\succeq 0.
\end{aligned}
\right.
\]
\end{lemma}
The following lemma expresses the trace of a generalized Schur complement as a minimization over linear maps. In particular, we use this representation in the proof of Theorem \ref{UniqueThm} to establish positive definiteness of the least-favorable covariance, a key step in proving uniqueness of the robust estimator.
\begin{lemma}\label{HelpfulRewrite}
Let $S= \begin{pmatrix} S_{xx} & S_{xy} \\ S_{yx}  & S_{yy} \end{pmatrix} \in \mathbb{S}_+^{n+m}$. Then
\begin{equation}\label{EqnHelpfulRewrite}
    \Tr\left(
        S_{xx} - S_{xy}S_{yy}^\dagger S_{yx}
    \right)
    =
    \inf_{K \in \R^{n \times m}}
    \Tr\left([I_n,-K]S[I_n,-K]^\top\right).
\end{equation}
\end{lemma}
\begin{proof}
Set $K_0=S_{xy}S_{yy}^\dagger$. By Lemma~\ref{GeneralSchurComplement}, $K_0S_{yy}=S_{xy}$ and $S_{yy}K_0^\top=S_{yx}$. Hence
\[
[I_n,-K]S[I_n,-K]^\top
=
S_{xx}-S_{xy}S_{yy}^\dagger S_{yx}
+(K-K_0)S_{yy}(K-K_0)^\top.
\]
Since $S_{yy}\succeq0$, $\Tr \left([I_n,-K]S[I_n,-K]^\top\right) \ge \Tr \left(S_{xx}-S_{xy}S_{yy}^\dagger S_{yx}\right)$ for any $K\in\R^{n\times m}$, with equality at $K=K_0$. This implies \eqref{EqnHelpfulRewrite}.
\end{proof}
As adapted from \cite[p. 8]{NguyenShafieezadehAbadehKuhnEsfahani2021}, the following result allows to rewrite the matrix square-root terms in the adapted Bures-Wasserstein distance as semidefinite constraints.
\begin{lemma}\label{ConvolutedTraceTermRewrite}
Let $A, B \in\mathbb{S}_+^n$, $Z \in \R^{n \times n}$. Then
\[
\Tr\!\left(\left(A^{1/2} B A^{1/2}\right)^{1/2}\right)
=
\max\left\{
\Tr(Z) :
\begin{pmatrix}
A & Z \\
Z^\top & B
\end{pmatrix}
\succeq 0
\right\}.
\]
\end{lemma}
Conditional distributions of Gaussians can be described as follows.
\begin{lemma}[{\cite[p. 116]{Eaton2007}}]\label{ConditionalGaussian}
Assume that for $t \in \T \setminus \{T\}$, the joint vector $(X_{t+1}; X_{0:t})$ is Gaussian with mean $(m_{t+1}; m_{0:t})$ and covariance
\[
\begin{pmatrix}
\Sigma_{t+1,t+1} & \Sigma_{t+1,0:t} \\
\Sigma_{0:t,t+1} & \Sigma_{0:t,0:t}
\end{pmatrix}.
\]
Then, it holds that
\[
\cL(X_{t+1}\mid X_{0:t}=x_{0:t})
=
\cN\!\left(
m_{t+1}
+
\Sigma_{t+1,0:t}\Sigma_{0:t,0:t}^\dagger
(x_{0:t}-m_{0:t}),
\,
\Sigma_{t+1,t+1}
-
\Sigma_{t+1,0:t}
\Sigma_{0:t,0:t}^\dagger
\Sigma_{0:t,t+1}
\right),
\]
where $\Sigma_{0:t,0:t}^\dagger$ denotes the Moore-Penrose generalized inverse of $\Sigma_{0:t,0:t}$.
\end{lemma}
We use this to identify the optimal causal estimator under a Gaussian law and express its MSE in terms of covariance matrices, which is a key step in deriving (SDP).

\subsection{Self-concordant barrier and its derivatives}
The following definition originates from Definitions 5.1.1 and 5.3.2 in \cite{Nesterov2018}.

\begin{definition}[$\vartheta$-self-concordant barrier]\label{Def:SelfConcordantBarrier}
Let $Q\subseteq\mathbb{R}^N$ be closed, convex with $\operatorname{int}Q \neq \emptyset$, and let $\vartheta\geq 0$. A proper, closed, convex function $\Phi:\mathbb{R}^N\to\mathbb{R}\cup\{+\infty\}$ with $\operatorname{dom}\Phi=\operatorname{int}Q$ is called a \emph{$\vartheta$-self-concordant barrier} for $Q$ if $\Phi\in C^3(\operatorname{int}Q)$ and, for every $x\in\operatorname{int}Q$ and $h\in\mathbb{R}^N$,
\begin{align*}
|D^3\Phi(x)[h,h,h]| &\leq 2\bigl\langle\nabla^2\Phi(x)h,h\bigr\rangle^{3/2}, \\
\langle\nabla\Phi(x),h\rangle^2 &\leq \vartheta\langle\nabla^2\Phi(x)h,h\rangle,
\end{align*}
where $D^3\Phi(x)[h,h,h] :=\frac{d^3}{ds^3}\Phi(x+sh)|_{s=0}$.
\end{definition}

\begin{lemma}\label{Lem:PhiBarrier}
The function
\[
\Phi(x)=
-\log\det \Sigma_{Y_{0:T},Y_{0:T}}
-\sum_{t=0}^{T}\log\det E_t
-\sum_{t=0}^{T}\log\det S_t
-\sum_{t=0}^{T}\log\det B^{AW}_t
-\log b_{AW}
\]
is a $\vartheta$-self-concordant barrier for $\mathrm{(SDP)}$ with $\vartheta=\tau(3m+4n)+1$.
\end{lemma}
\begin{proof}
Note first that $\Phi(x)$ is convex in $x$. This holds for the term involving $E_t$ as the map $(A,B) \mapsto A B^{-1} A^\top$ with $B \succ 0$ is convex (see \cite[p. 437]{Bernstein}), and for the other terms since $\Sigma$, $S_t$, $B^{AW}_t$, $b_{AW}$ are affine in $x$.

Fix an interior point $x \in \R^N$ of the feasibility set of (SDP) and an arbitrary direction $h \in \R^N$. We consider derivatives along $x+sh$ at $s=0$, which we indicate by dots. We build a symmetric block matrix $\sigma_a$ of order $d\tau$ by first adding the diagonal block $\Sigma_{Y_{0:T},Y_{0:T}}^{-1/2}\dot\Sigma_{Y_{0:T},Y_{0:T}}\Sigma_{Y_{0:T},Y_{0:T}}^{-1/2}$ and then, for all $t \in \T$ sequentially, appending the diagonal blocks $E_t^{-1/2}\dot E_tE_t^{-1/2}$. We set the off-diagonal block in block-row belonging to $t\in\T$ and the first block-column to equal
\[
E_t^{-1/2} \bigl( \dot\Sigma_{X_t,Y_{0:t}}
-\Sigma_{X_t,Y_{0:t}}
 \Sigma_{Y_{0:t},Y_{0:t}}^{-1}
 \dot\Sigma_{Y_{0:t},Y_{0:t}}
\bigr) \Sigma_{Y_{0:t},Y_{0:t}}^{-1}
\bigl(\Sigma_{Y_{0:T},Y_{0:T}}^{1/2}\bigr)_{0:t,0:T}.
\]
By block symmetry of $\sigma_a$, this defines their symmetric counterpart blocks. All other blocks are set to zero.

We then define the symmetric matrix $\sigma_b$ by appending diagonally to $\sigma_a$ the blocks
\[
S_t^{-1/2} \dot S_t S_t^{-1/2},
\qquad
(B_t^{AW})^{-1/2}\dot B_t^{AW}(B_t^{AW})^{-1/2},
\qquad
\frac{\dot b_{AW}}{b_{AW}}.
\]
Then, $\sigma_b$ has order $\vartheta=\tau(3m+4n)+1$. A tedious but straightforward computation shows the first three derivatives of $\Phi$ to be $-\Tr(\sigma_b)$, $\Tr(\sigma_b^2)$, and $-2 \Tr(\sigma_b^3)$, respectively. Thus, writing $\lambda_1,\ldots,\lambda_\vartheta$ for the eigenvalues of $\sigma_b$, we obtain
\[
D\Phi(x)[h] = -\sum_{i=1}^{\vartheta}\lambda_i,\qquad
D^2\Phi(x)[h,h]= \sum_{i=1}^{\vartheta}\lambda_i^2,\qquad
D^3\Phi(x)[h,h,h]= -2\sum_{i=1}^{\vartheta}\lambda_i^3.
\]
Since $|\lambda_i|\le\sqrt{\sum_{i=1}^\vartheta\lambda_i^2}$ implies $2\sum_{i=1}^\vartheta|\lambda_i|^3 \le 2\left(\sum_{i=1}^\vartheta\lambda_i^2\right)^{3/2}$, and using Cauchy-Schwarz inequality, $\left(\sum_{i=1}^\vartheta\lambda_i\right)^2 \le \vartheta\sum_{i=1}^\vartheta\lambda_i^2$, we obtain
\begin{align*}
|D^3\Phi(x)[h,h,h]| &\le 2\bigl(D^2\Phi(x)[h,h]\bigr)^{3/2}, \\
(D\Phi(x)[h])^2 &\le \vartheta D^2\Phi(x)[h,h].
\end{align*}
Further, since the feasible domain of (SDP) is bounded and $\det\Sigma_t = \det\Sigma_{Y_{0:t},Y_{0:t}}\det E_t$, the value $\det\Sigma_t$ approaches $0$ if and only if either $\det E_t$ or $\det\Sigma_{Y_{0:t},Y_{0:t}}$ does. More generally, we approach the boundary of the feasible domain if and only if one of the terms in $\Phi(x)$ degenerates. Thus, we conclude that $\Phi$ is a $\vartheta$-self-concordant barrier by Definition~\ref{Def:SelfConcordantBarrier}.
\end{proof}

\begin{remark}[Partial derivatives of $\Phi$]
Since $\det\Sigma_t = \det\Sigma_{Y_{0:t},Y_{0:t}}\det E_t$, note that
\[
\Phi(x)=-\sum_{t=0}^T\log\det\Sigma_t
+\sum_{t=0}^{T-1}\log\det\Sigma_{Y_{0:t},Y_{0:t}}-\sum_{t=0}^T\log\det S_t
-\sum_{t=0}^T\log\det B_t^{AW} -\log b_{AW}.
\]
For a coordinate $x_i$, we write $\partial_i=\partial/\partial x_i$. Using the chain rule and Jacobi's formula, differentiating yields
\begin{align}
\partial_i\Phi(x) =&
-\sum_{t=0}^T\Tr(\Sigma_t^{-1}\partial_i\Sigma_t) +\sum_{t=0}^{T-1}\Tr (\Sigma_{Y_{0:t},Y_{0:t}}^{-1}\partial_i\Sigma_{Y_{0:t},Y_{0:t}} )
-\sum_{t=0}^T\Tr(S_t^{-1}\partial_iS_t) \nonumber\\
&-\sum_{t=0}^T\Tr\left((B_t^{AW})^{-1}\partial_iB_t^{AW}\right) -\frac{\partial_i b_{AW}}{b_{AW}}. \label{Eqn:1stDerivative}
\end{align}
A rank-one matrix can be written as $u_1u_2^\top$ for some vectors $u_1$, $u_2$. The derivatives appearing in \eqref{Eqn:1stDerivative} are either $0$, rank-one matrices, or sums of two such matrices.

Moreover, $\partial_{ij}^2\Sigma_t=\partial_{ij}^2S_t=\partial_{ij}^2B_t^{AW}=\partial_{ij}^2b_{AW}=0$ since they are affine functions in $x$. Using the latter and again Jacobi's formula, the chain rule, and the product rule, we obtain
\begin{align}
\partial_{ij}^2\Phi(x) =& \sum_{t=0}^T  \Tr \left(\Sigma_t^{-1}\partial_i\Sigma_t\Sigma_t^{-1}\partial_j\Sigma_t\right)
-\sum_{t=0}^{T-1} \Tr (\Sigma_{Y_{0:t},Y_{0:t}}^{-1}\partial_i\Sigma_{Y_{0:t},Y_{0:t}}\Sigma_{Y_{0:t},Y_{0:t}}^{-1}\partial_j\Sigma_{Y_{0:t},Y_{0:t}}) \nonumber\\
&+\sum_{t=0}^T  \Tr(S_t^{-1}\partial_iS_tS_t^{-1}\partial_jS_t) + \sum_{t=0}^T \Tr \left( (B_t^{AW})^{-1}\partial_iB_t^{AW}(B_t^{AW})^{-1}\partial_jB_t^{AW} \right) \nonumber\\
&+\frac{\partial_i b_{AW}\partial_j b_{AW}} {(b_{AW})^2}. \label{Eqn:2ndDerivative}
\end{align}
\end{remark}

\begin{remark}[Structure of the partial derivatives of $\Phi$]
Differentiating $\Sigma_t$ with respect to $(B_s^{\mathrm{Cov}})_{ij}$ for $s\leq t$ yields
\[
\partial_{(B_s^{\mathrm{Cov}})_{ij}}\Sigma_t
=
\begin{cases}
uv^\top+vu^\top, & i\neq j,\\
uu^\top, & i=j,
\end{cases}
\]
with
\[
u=
\begin{pmatrix}
(M_YU)_{0:t,s}e_i\\
(M_XU)_{t,s}e_i
\end{pmatrix},
\qquad
v=
\begin{pmatrix}
(M_YU)_{0:t,s}e_j\\
(M_XU)_{t,s}e_j
\end{pmatrix},
\]
where $e_i\in\mathbb{R}^d$ denotes the $i$-th standard basis vector. For the derivative with respect to $(S_t)_{ij}$, the same formula holds with a negative sign and $u=(0;e_i)$, $v=(0;e_j)$, where now $e_i,e_j\in\R^n$. The variables $Z_s$ do not affect $\Sigma_t$, thus their derivatives vanish.
\end{remark}

\begin{remark}
Note that, for matrices $A$, $B$ and rank-one matrices $u_1u_2^\top$ and $v_1v_2^\top$,
\begin{equation}\label{Eqn:LowRankAccess}
\Tr (Au_1u_2^\top B v_1v_2^\top) =
(v_2^\top A u_1)(u_2^\top B v_1),
\qquad
\Tr (Au_1u_2^\top) = u_2^\top A u_1,
\end{equation}
reducing the convoluted trace term to scalar products.
\end{remark}
\begin{remark}
For vectors $u=(u_1;u_2)$, $v=(v_1;v_2)$ with $u_1,v_1\in\mathbb{R}^{m(t+1)}$ and $u_2,v_2\in\mathbb{R}^n$, using the block-inverse formula for $\Sigma_t$ with its Schur complement $E_t$, we decompose
\begin{equation}\label{Eqn:InnerProductDecomposeSigmat}
u^\top \Sigma^{-1}_t v = (L_{0:t}^{-1} u_1)^\top (L_{0:t}^{-1} v_1) + (u_2- \Sigma_{X_t,Y_{0:t}} \Sigma_{Y_{0:t},Y_{0:t}}^{-1}u_1 )^\top E_t^{-1} (v_2-\Sigma_{X_t,Y_{0:t}}\Sigma_{Y_{0:t},Y_{0:t}}^{-1}v_1).
\end{equation}
In addition,
\begin{equation}\label{Eqn:InnerProductDecomposeSigmaY0t}
\Sigma_{X_t,Y_{0:t}} \Sigma_{Y_{0:t},Y_{0:t}}^{-1}u_1= (\Sigma_{X_{0:T},Y_{0:T}}L^{-\top})_{t,0:t} L_{0:t,0:t}^{-1} u_1,
\end{equation}
\begin{equation}\label{Eqn:DecomposeInTime}
(M_YU)_{0:t,0:T}^{\top}\Sigma_{Y_{0:t},Y_{0:t}}^{-1}(M_YU)_{0:t,0:T} = \sum_{s=0}^t(L^{-1}M_YU)_{s,0:T}^{\top}(L^{-1}M_YU)_{s,0:T}.
\end{equation}
\end{remark}

\subsubsection*{Proof of Theorem~\ref{ThmComplexity}}\label{SectionProofThmComplexity}
\begin{proof}[Proof of Theorem~\ref{ThmComplexity}]
We first record that multiplying two matrices in $\R^{a \times b}$ and $\R^{b \times c}$ takes $O(abc)$ arithmetic operations. Cholesky-factoring a matrix in $\mathbb{S}_+^a$ takes $O(a^3)$ operations. Computing the trace of a $\R^{a \times a}$-matrix requires $O(a)$ operations. Solving a system $L L^\top x=y$ for $x$, with $L \in \R^{a \times a}$ lower-triangular, needs $O(a^2)$ operations; and hence solving $L L^\top X = Y$ for $X \in \R^{a \times a}$ with $Y \in \R^{a \times a}$ takes $O(a^3)$ operations.

Now, we count the arithmetic operations required for each step in Phase 3, starting with the function \textit{COMPUTE-DERIVATIVES} in in lines \ref*{line:FunctionStart}-\ref*{line:FunctionEnd}. Line 2 multiplies several matrices in $\R^{d \tau \times d\tau}$, incurring a cost of $O(\tau^3)$ operations. As $\Sigma_{Y_{0:t},Y_{0:t}}\in\R^{m\tau \times m\tau}$, line 3 causes a one-time cost of $O(\tau^3)$. Since $M_YU \in \R^{m \tau \times d \tau}$, the first triangular solve in line 4 comes with cost $O\bigl((m \tau)^2 (d\tau)\bigr)=O(\tau^3)$. As $\Sigma_{X_{0:T},Y_{0:T}} \in \R^{n \tau \times m \tau}$, the second triangular solve in line 4 uses $O\bigl((m \tau)^2 (n\tau)\bigr)=O(\tau^3)$ operations. Because $P_s, A^\mathrm{Cov}_s \in \R^{d \times d}$, line 5 involves $O(d^2) + O(\tau)=O(\tau)$ operations. Let us now consider the for-loop starting in line 6. Since $L^{-1} M_Y U \in \R^{m \tau \times d \tau}$ the product in the sum update is of a $\R^{d(t+1) \times m}$- and $\R^{m \times d(t+1)}$-matrix, using $O \bigl(m d^2 (t+1)^2 \bigr)=O \bigl((t+1)^2 \bigr)$ operations. Over the whole for-loop, this uses $\sum_{t=0}^T O \bigl((t+1)^2 \bigr) = O(\tau^3)$ operations. Regarding line 8, since $\Sigma_{X_t,X_t}, S_t \in \R^{n \times n}$, $( \Sigma_{X_{0:T},Y_{0:T}}L^{-\top} )_{t,0:t} \in \R^{n \times m (t+1)}$, the multiplication costs $O(n^2m(t+1))$, while the addition cost does not grow with $\tau$, causing a total cost over the for-loop of $\sum_{t=0}^TO(t+1)=O(\tau^2)$. In line 9, the assembly of $\Sigma_t\in\mathbb{S}^{m(t+1)+n}$ costs writing $O \bigl( (m(t+1)+n)^2 \bigr)=O\bigl( (t+1)^2 \bigr)$ entries, the other assembly and update are of constant cost in $\tau$. Over the whole for-loop, this uses $O(\tau^3)$ operations. Regarding line \ref*{line:FactorizeESB}, since $E_t,S_t \in \mathbb{S}^n$, $B^{AW}_t \in \mathbb{S}^{2d}$, their Cholesky factorization uses $O(2n^3+4d^2)=O(1)$. Throughout the entire for-loop, this costs $O(\tau)$. For line 11, there are $O(t+1)$ relevant derivative directions for time $t$, leading to $O\bigl((t+1)^2\bigr)$ scalar products. Note that \eqref{Eqn:InnerProductDecomposeSigmat} splits computing $u^\top \Sigma_t^{-1} v$ in two parts. Its first summand can be read from the previously computed sum \eqref{Eqn:DecomposeInTime}, since the involved vectors are either columns of $(M_YU)_{0:t,0:T}$ or $0$. For the second part, \eqref{Eqn:InnerProductDecomposeSigmaY0t} allows us to reuse line~\ref*{line:Stored2Factors} to compute all expressions $\Sigma_{X_t,Y_{0:t}}\Sigma_{Y_{0:t},Y_{0:t}}^{-1}u_1$. Since $E_t\in\mathbb{S}_{++}^n$ has fixed dimension, all remaining pairwise products involving $E_t^{-1}$ can likewise be computed in $O((t+1)^2)$ operations. For line 13, the terms involving $\Sigma_t^{-1}$ and $\Sigma_{Y_{0:t},Y_{0:t}}^{-1}$ each require $O(t+1)$ operations at time $t$, using the scalar products stored in line~\ref*{line:products} and the sum \eqref{Eqn:DecomposeInTime}. Their total cost is therefore $O(\tau^2)$. Since $S_t$ and $B_t^{AW}$ have fixed dimensions, their contributions require $O(\tau)$ operations over the horizon. The term involving $b_{AW}$ requires $O(\tau)$ operations, as it depends on $O(\tau)$ decision variables. Hence, line 13 costs $O(\tau^2)$ operations. For line 14, the terms involving $\Sigma_t^{-1}$ and $\Sigma_{Y_{0:t},Y_{0:t}}^{-1}$ each require $O((t+1)^2)$ operations at time $t$. By \eqref{Eqn:LowRankAccess}, these traces are evaluated in constant time using the stored scalar products. Summing over all time steps gives $O(\tau^3)$ operations. The terms involving $S_t$ and $B_t^{AW}$ require $O(\tau)$ operations altogether. Finally, since $b_{AW}$ is affine in $O(\tau)$ variables, its Hessian contribution is a rank-one outer product of its gradient with itself requiring $O(\tau^2)$ operations to assemble. Hence, line 14 uses $O(\tau^3)$ operations. Consequently, over the entire function \textit{COMPUTE-DERIVATIVES}, there are $O(\tau^3)$ operations required.

Phase 1 does not need any iterations. By assumption, the initialization $x^{(0)}$ already satisfies condition \eqref{Eqn:AnalyticCenterNewtonDecrement}, so Phase 2 does not occur. Following the proof of \cite[Thm 5.3.11, pp. 381-382]{Nesterov2018}, under the prescribed condition on the starting point $x^{(0)}$, Phase 3 requires at most $O(\sqrt{\vartheta} \log(2+{\vartheta \|c\|^*_{x_\Phi^*}}/{\varepsilon}))=O(\sqrt{\tau} \log(2+{\tau \|c\|^*_{x_\Phi^*}}/{\varepsilon}))$ iterations to reach the prescribed accuracy. Multiplying the required operations per step with the iteration count gives
\[
O(\tau^3) \cdot O(\sqrt{\tau} \log(2+{\tau \|c\|^*_{x_\Phi^*}}/{\varepsilon})) = O(\tau^{7/2} \log({2+\tau \|c\|^*_{x_\Phi^*}}/{\varepsilon})).
\]
\vspace{-1.75em}
\end{proof}

\subsection*{Acknowledgments}
B. Acciaio gratefully acknowledges financial support
from the Swiss National Science Foundation (SNSF) through the Grant 200021E\_232417.

\subsection*{AI statement}
The authors produced all results and proofs themselves, with the exception of Lemmas~\ref{HelpfulRewrite} and~\ref{Lem:PhiBarrier}, which are due to ChatGPT-5.6~Sol. The authors verified those proofs and rewrote them for clarity. The code available in the accompanying GitHub repository was mainly generated using ChatGPT-6~Sol, while we did subsequently review and adapt it. ChatGPT-6~Sol was also used for proofreading and to polish the writing.

\printbibliography

\end{document}